\documentclass[11pt]{article}
\usepackage[margin=0.9in]{geometry}
\usepackage{amsmath,amssymb,amsthm,booktabs,array,microtype,xurl}
\usepackage{graphicx}
\newcommand{\familynet}[1]{\includegraphics[scale=.17197]{figures/#1.pdf}}
\newcommand{\familyview}[1]{%
  \makebox[.5\linewidth][c]{\raisebox{-.5\height}{%
    \familynet{#1}}}}

\usepackage{float}
\usepackage{placeins}
\usepackage{tikz}
\usetikzlibrary{arrows.meta,calc}
\usepackage[colorlinks,linkcolor=blue,urlcolor=blue,citecolor=blue]{hyperref}
\newtheorem{lemma}{Lemma}[section]
\newtheorem{proposition}[lemma]{Proposition}

\newtheorem{corollary}[lemma]{Corollary}
\newtheorem{maintheorem}{Theorem}

\theoremstyle{remark}

\newcommand{\conv}{\operatorname{conv}}
\newcommand{\aff}{\operatorname{aff}}

\newcommand{\R}{\mathbb R}

\newif\ifsemicolonmark
\semicolonmarkfalse

\newcommand{\unitsegment}{I}
\newcommand{\twistsign}{\otimes}

\NewDocumentCommand{\polyprod}{s m m}{%
  \{#2\}\times\IfBooleanTF{#1}{\bigl(#3\bigr)}{#3}}
\NewDocumentCommand{\twist}{s o m m}{%
  \{#3\}\twistsign
  \IfValueTF{#2}{%
    \ifsemicolonmark
      \bigl(#4;#2\bigr)%
    \else
      _{#2}\IfBooleanTF{#1}{\bigl(#4\bigr)}{#4}%
    \fi
  }{\IfBooleanTF{#1}{\bigl(#4\bigr)}{#4}}}
\title{Convex Polytopes with Regular $2$-Faces:\\
Infinite Families and Finitely Many Exceptions}
\hypersetup{pdftitle={Convex Polytopes with Regular 2-Faces: Infinite Families and Finitely Many Exceptions},
  pdfauthor={Matthew Self}}
\author{Matthew Self}
\date{December 31, 2026}
\begin{document}
\maketitle
\begingroup
\renewcommand{\thefootnote}{}
\begin{NoHyper}
\footnotetext{Emerald Hills, California, USA.
  Corresponding author: \texttt{matthew@mself.com}.
  ORCID 0009-0003-1103-3967.}
\end{NoHyper}
\endgroup

\begin{abstract}
We extend the large-face theorem of Gr\"unbaum and Johnson from polyhedra
to all convex polytopes with regular $2$-faces. We show that in every
dimension $d\ge3$, a polygonal face with sufficiently many sides forces
the polytope to be a Cartesian polygon product or a two-level twisted
polygon product, with a threshold depending only on $d$. We also show
that any such threshold must grow at least as fast as $\sqrt d$.
In each dimension, iterating these constructions gives a finite collection
of infinite families. Only finitely many convex polytopes with regular
$2$-faces lie outside these families, up to similarity. There are three
infinite families in dimension $4$ and $120$ in dimension $5$. We
further show that any polygonal face above the threshold can serve
as one factor of the product, and the other is a $(d-2)$-face of the
original polytope.
\end{abstract}



\section{Introduction}

In dimension $3$, the convex polyhedra with regular faces consist of
the two infinite families of $p$-gonal prisms $P_p$ and antiprisms $A_p$
and a set $\mathcal E_3$ of $108$ \emph{exceptional polyhedra}.
These are the three Platonic solids other than the cube and octahedron,
the $13$ Archimedean solids, and the $92$ nonuniform Johnson solids.
Gr\"unbaum and Johnson showed that a face with more than ten sides
forces a prism or an antiprism~\cite{grunbaum-johnson}.
Johnson listed the nonuniform solids~\cite{johnson}, and
Zalgaller proved the list complete~\cite{zalgaller}.

A natural extension of this problem to higher dimensions is to classify
the convex polytopes whose $2$-faces are regular polygons---the
\emph{convex regular-faced} (CRF) polytopes.
The class is large even in dimension $4$, where the special cuts
of the $600$-cell alone give more than $314$ million
examples~\cite{special-cuts}.

Earlier classifications of convex polytopes impose additional conditions.
For $d\ge4$, R.~Blind and G.~Blind classified the subclass of convex $d$-polytopes
whose $(d-1)$-faces, or facets, are regular polytopes~\cite{blind-tetrahedral,blind-congruent,blind-regular}.
Conway and Guy announced the enumeration of the convex \emph{uniform}
$4$-polytopes in 1965~\cite{conway-guy}, and M\"oller proved completeness
in 2004~\cite{moeller}. A polytope is uniform if its symmetries act
transitively on its vertices and its facets are uniform, with regular
polygons as the base case.

In dimension $4$, the CRF polytopes include three infinite families.
The two uniform families are the duoprisms
and the prisms over antiprisms. The nonuniform family consists of
prism--biantiprism rings first described by Klitzing~\cite[entry~4.174]{klitzing}.
In 2021, mr\_e\_man proposed that only finitely many CRF $4$-polytopes
lie outside these families, and in 2025 he reported a cutoff of $20$ sides
based on an enumeration of spherical vertex figures~\cite{mr-e-man-large}.
Our geometric proof independently establishes the large-face and
finiteness conclusions, but without determining the cutoff.

For $d\ge5$, contributors to the Hi.gher.Space forum\footnote{At the time
of writing, the forum is offline. The Internet Archive preserves some of
its discussions.} described two constructions that give
infinite families of CRF polytopes~\cite{student91,klitzing-products,mr-e-man-twists}.
The \emph{Cartesian polygon product} $\polyprod{p}{X}$ and the
\emph{twisted polygon product} $\twist[\mathfrak m]{p}{X}$ generalize
the prism and antiprism, respectively. Both adjoin a regular $p$-gon
to a polytope $X$, increasing its dimension by two.
Klitzing's catalog includes examples in dimensions $5$, $6$, and
$7$~\cite{klitzing-catalog}.

In a 2022 discussion with mr\_e\_man, quickfur raised a
version of the central question of this paper~\cite{bounded-polygons-discussion}.
In our terminology, does a polygonal face with sufficiently many sides
force one of these two constructions?

We prove that the answer is yes in every dimension $d\ge3$.
Moreover, any sufficiently large polygonal face can serve as the polygon factor.
The polygon factors removed in the proof can be restored in any
order (Proposition~\ref{prop:interchange}).
In each dimension we start with a finite list of \emph{cores} and
adjoin polygons by the two constructions. Varying the number of sides
of each polygon gives finitely many infinite families that account for all but
finitely many CRF $d$-polytopes (Theorem~\ref{thm:recursive-classification}).

The cutoff necessarily depends on the dimension. Let $N_d$ be the largest
number of sides of a polygonal face of a CRF $d$-polytope outside these
families. By adding a single vertex to a Cartesian product, we show that
\[
 N_d\ge\left\lfloor\pi\sqrt{2(d-2)}\right\rfloor
 \qquad(d\ge4).
\]
Variations of this construction give exceptional polytopes with a
$20$-gon in dimensions $4$ and $5$ and a $24$-gon in dimension $8$
(Section~\ref{sec:cutoff-growth}).

For uniform polytopes, by contrast, the cutoff is $10$ in every
dimension $d\ge3$. In fact, the author shows in a separate
paper~\cite[Theorem~1]{self-uniform} that any $p$-gonal face with
$p\notin\{3,4,5,6,8,10\}$ forces a Cartesian product of a regular
$p$-gon or a uniform $p$-gonal antiprism with a uniform polytope.

Table~\ref{tab:polygon-families} summarizes the families in each dimension.
Here $\{p\}$ denotes a regular $p$-gon, $\unitsegment$ the unit segment,
and $X$ the $(d-2)$-dimensional polytope to which the polygon is adjoined.

\begin{table}[H]
\centering\small
\setlength{\tabcolsep}{4.5pt}
\renewcommand{\arraystretch}{1.18}
\begin{tabular}{@{}cccccc@{}}
\toprule
$d$ & $X$ & Infinite families & Count & Exceptions & Cutoff $N_d$\\
\midrule
$3$ & $\unitsegment$ & $\polyprod{p}{\unitsegment},\quad \twist{p}{\unitsegment}$ & $2$ & $\mathcal E_3$ ($108$) & $10$~\cite{grunbaum-johnson}\\
\midrule[.2pt]
$4$ & $\{q\}$ & $\polyprod{p}{\{q\}},\quad \twist{p}{\{3\}},\quad \twist{p}{\{4\}}$ & $3$ & \begin{tabular}[c]{@{}c@{}}Finitely\\ many\end{tabular} & \begin{tabular}[c]{@{}c@{}}
  $20$~\cite{mr-e-man-large}\\
  (reported)
  \end{tabular}\\
\midrule[.2pt]
$5$ & \begin{tabular}[c]{@{}c@{}}
  $P_q,\ A_q$\\
  $E,\ P_3$
  \end{tabular} & \begin{tabular}[c]{@{}c@{}}
  $\polyprod*{p}{\polyprod{q}{\unitsegment}},\quad \polyprod*{p}{\twist{q}{\unitsegment}},\quad \twist*{p}{\twist{q}{\unitsegment}}$\\
  $\polyprod{p}{E},\quad \twist[\mathfrak m]{p}{E},\quad (\twist{p}{\{3\}})\times\unitsegment$
  \end{tabular} & $120$ & \begin{tabular}[c]{@{}c@{}}Finitely\\ many\end{tabular} & $\ge 20$\\
\midrule[.2pt]
$d\ge6$ & $X_{d-2}$ & $\polyprod{p}{X_{d-2}},\quad \twist[\mathfrak m]{p}{X_{d-2}}$ & Finite & \begin{tabular}[c]{@{}c@{}}Finitely\\ many\end{tabular} & $\ge\lfloor\pi\sqrt{2(d-2)}\rfloor$\\
\bottomrule
\end{tabular}
\caption{Infinite families and exceptions in each dimension.
The cutoff $N_d$ is the largest number of sides of a polygonal face
occurring outside the listed families. It is finite in every dimension.
The subscript $\mathfrak m$ specifies a two-level marking of $X$
(Section~\ref{sec:two-products}).
$E$ ranges over the $108$ exceptional polyhedra in $\mathcal E_3$, and
$(E,\mathfrak m)$ ranges over their eight inequivalent two-level markings.
The separate entry $P_3$ uses the $2+4$ marking in Figure~\ref{fig:two-level-inputs}(i).}
\label{tab:polygon-families}
\end{table}

The main geometric difficulty is to rule out additional vertices
outside the convex hull of the parallel copies of the polygon.
We show that certain angles sum to nearly a half-turn and that,
for sufficiently large polygons, the sum must be exactly a half-turn.
This equality determines the transverse face and ultimately the
entire polytope.

Section~\ref{sec:polygon-products} develops the two constructions.
Sections~\ref{sec:families} and~\ref{sec:five-d-families} describe the
families in dimensions $4$ and $5$, and Section~\ref{sec:recursive-families}
states the general classification.
We first prove the classification in dimension $4$ (Theorem~\ref{thm:main}).
This result and the classical classification in dimension $3$
serve as the base cases for the inductive proof of
Theorem~\ref{thm:recursive-classification}. We then specialize to
dimension $5$ to obtain Theorem~\ref{thm:five-d-classification}.

\section{Polygon products}\label{sec:polygon-products}

Throughout, we normalize the common edge length to $1$, so classification
up to similarity reduces to classification up to congruence.
In identities between polytopes, $=$ denotes equality up to congruence.
The \emph{size} of a polygon is its number of sides.

\subsection{Prisms and antiprisms}

Center a regular $p$-gon at each endpoint of the unit segment $\unitsegment$,
with both polygons perpendicular to $\unitsegment$.
With the two polygons aligned, their convex hull is the prism $P_p$.
Rotate one polygon by half a step ($\pi/p$) about its center and bring
the polygons closer together until the \emph{lateral edges} joining
them again have unit length. Their convex hull is now the antiprism $A_p$.

\begin{figure}[H]
\centering
\begin{tikzpicture}[line join=round,line cap=round,font=\small]
\definecolor{prismface}{HTML}{438BC1}
\definecolor{antiface}{HTML}{32A392}
\definecolor{transverse}{HTML}{F9DB53}
\tikzset{
  solid edge/.style={draw=black!80,line width=.62pt},
  back edge/.style={draw=black!48,dash pattern=on 2pt off 1.6pt,line width=.46pt},
  transverse edge/.style={draw=transverse,line width=2.5pt,
                           preaction={draw=black!72,line width=3.3pt}}}
\pgfmathsetmacro{\radiusP}{1/(2*sin(36))}
\pgfmathsetmacro{\heightA}{sqrt(1-1/(2*(1+cos(36))))}
\pgfmathsetmacro{\az}{30}
\pgfmathsetmacro{\el}{-8}
\begin{scope}[x={({cos(\az)*1cm},{sin(\az)*sin(\el)*1cm})},
              y={({sin(\az)*1cm},{-cos(\az)*sin(\el)*1cm})},
              z={(0cm,{cos(\el)*1cm})},scale=1.89]
\foreach \twisted/\offset/\height in {0/0/1,1/3.1/\heightA}{
  \begin{scope}[xshift=\offset cm]
  \coordinate (L) at (-.5*\height,0,0);
  \coordinate (R) at (.5*\height,0,0);
  \foreach \k in {0,...,4}{
    \pgfmathsetmacro{\angleL}{90-72*\k}
    \pgfmathsetmacro{\angleR}{\angleL-36*\twisted}
    \coordinate (a\k) at ($(L)+(0,{\radiusP*cos(\angleL)},{\radiusP*sin(\angleL)})$);
    \coordinate (b\k) at ($(R)+(0,{\radiusP*cos(\angleR)},{\radiusP*sin(\angleR)})$);
  }
  \ifnum\twisted=0
    \node at (0,0,1.19) {(a) Prism $P_5=\polyprod{5}{\unitsegment}$};
    \draw[back edge] (a4)--(b4)--(b0) (b4)--(b3);
    \path[solid edge,fill=prismface,fill opacity=.90] (a3)--(b3)--(b2)--(a2)--cycle;
    \path[solid edge,fill=prismface,fill opacity=.53] (a0)--(b0)--(b1)--(a1)--cycle;
    \path[solid edge,fill=prismface,fill opacity=.77] (a1)--(b1)--(b2)--(a2)--cycle;
    \path[solid edge,fill=prismface,fill opacity=.65] (a0)--(a1)--(a2)--(a3)--(a4)--cycle;
    \draw[transverse edge] (a1)--(b1);
  \else
    \node at (0,0,1.19) {(b) Antiprism $A_5=\twist{5}{\unitsegment}$};
    \draw[back edge] (b0)--(b4)--(b3)--(b2) (a0)--(b4)--(a4)--(b3)--(a3);
    \path[solid edge,fill=antiface,fill opacity=.49] (a0)--(a1)--(b0)--cycle;
    \path[solid edge,fill=antiface,fill opacity=.68] (b0)--(b1)--(a1)--cycle;
    \path[solid edge,fill=antiface,fill opacity=.77] (a1)--(a2)--(b1)--cycle;
    \path[solid edge,fill=antiface,fill opacity=.60] (b1)--(b2)--(a2)--cycle;
    \path[solid edge,fill=antiface,fill opacity=.86] (a2)--(a3)--(b2)--cycle;
    \path[solid edge,fill=antiface,fill opacity=.64] (a0)--(a1)--(a2)--(a3)--(a4)--cycle;
    \draw[transverse edge] (a1)--(b1);
  \fi
  \end{scope}
}
\end{scope}
\end{tikzpicture}
\caption{Adjoining a pentagon to a unit segment. The yellow lateral edge
has length $1$ in both solids.}
\label{fig:edge-types}
\end{figure}
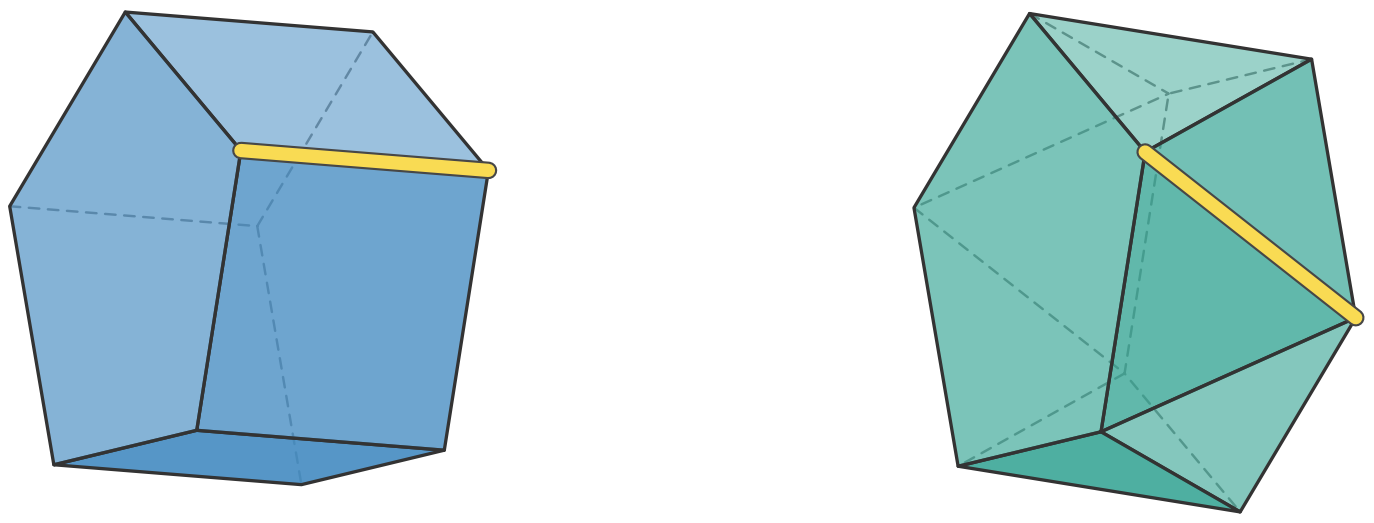

\subsection{Cartesian and twisted products}\label{sec:two-products}

We now replace the segment by a CRF polytope $X$, placing a regular
$p$-gon over each vertex of $X$.

\paragraph{Cartesian product.}
The \emph{Cartesian polygon product}
\[
 \polyprod{p}{X}
\]
is the convex hull of identically oriented regular $p$-gons centered
at the vertices of $X$ in parallel planes perpendicular to $X$.
Each edge of $X$ gives a $p$-prism.
The facets are $\polyprod{p}{F}$ for each facet $F$ of $X$ and
$e\times X$ for each edge $e$ of $\{p\}$. The latter are the $p$
prisms over $X$.

\paragraph{Twisted product.}
Suppose the vertices of $X$ lie on two parallel supporting
hyperplanes. A \emph{two-level marking} $\mathfrak m$ specifies
which vertices lie on each of these \emph{phase hyperplanes}.

Starting with the Cartesian product, rotate the polygons on one
level about their centers by $\pi/p$ and bring the levels closer
until the lateral edges joining them have unit length. The convex
hull of the resulting polygons is the \emph{twisted polygon product}
\[
 \twist[\mathfrak m]{p}{X}.
\]
We omit the marking when it is understood or unique up to symmetry.
Each edge of $X$ within a level gives a $p$-prism and each edge
between levels gives a $p$-antiprism.

The marking is \emph{admissible} for $p$ if the levels remain distinct
after compression. It gives an infinite family exactly when the original
level distance exceeds $1/2$, in which case it admits every sufficiently
large $p$. Appendix~\ref{sec:twist-construction} proves this criterion
and verifies that every admissible twisted product is CRF.

\paragraph{The transverse polytope.}
Both products have dimension $r+2$ when $X$ has dimension $r$.
In either product a face congruent to $X$ meets each $p$-gonal base
in one vertex (Lemma~\ref{lem:general-twist} for twisted products).
We therefore call $X$ the \emph{transverse polytope} and write
$X_r$ when we wish to indicate its dimension. In
Figure~\ref{fig:edge-types} the yellow edge is such a copy of $\unitsegment$.

\section{The dimension-4 families and result}\label{sec:families}

In dimension $4$ the transverse polytope is a regular polygon $\{q\}$.
The Cartesian product allows every $q\ge3$. The twisted product
allows only $q=3$ and $q=4$.

\subsection{Cartesian products}

\begin{figure}[htbp]
\centering
\begin{minipage}[t]{.47\textwidth}
\centering\small
(a) Duoprism $\polyprod{5}{\{4\}}$\par\smallskip
\familyview{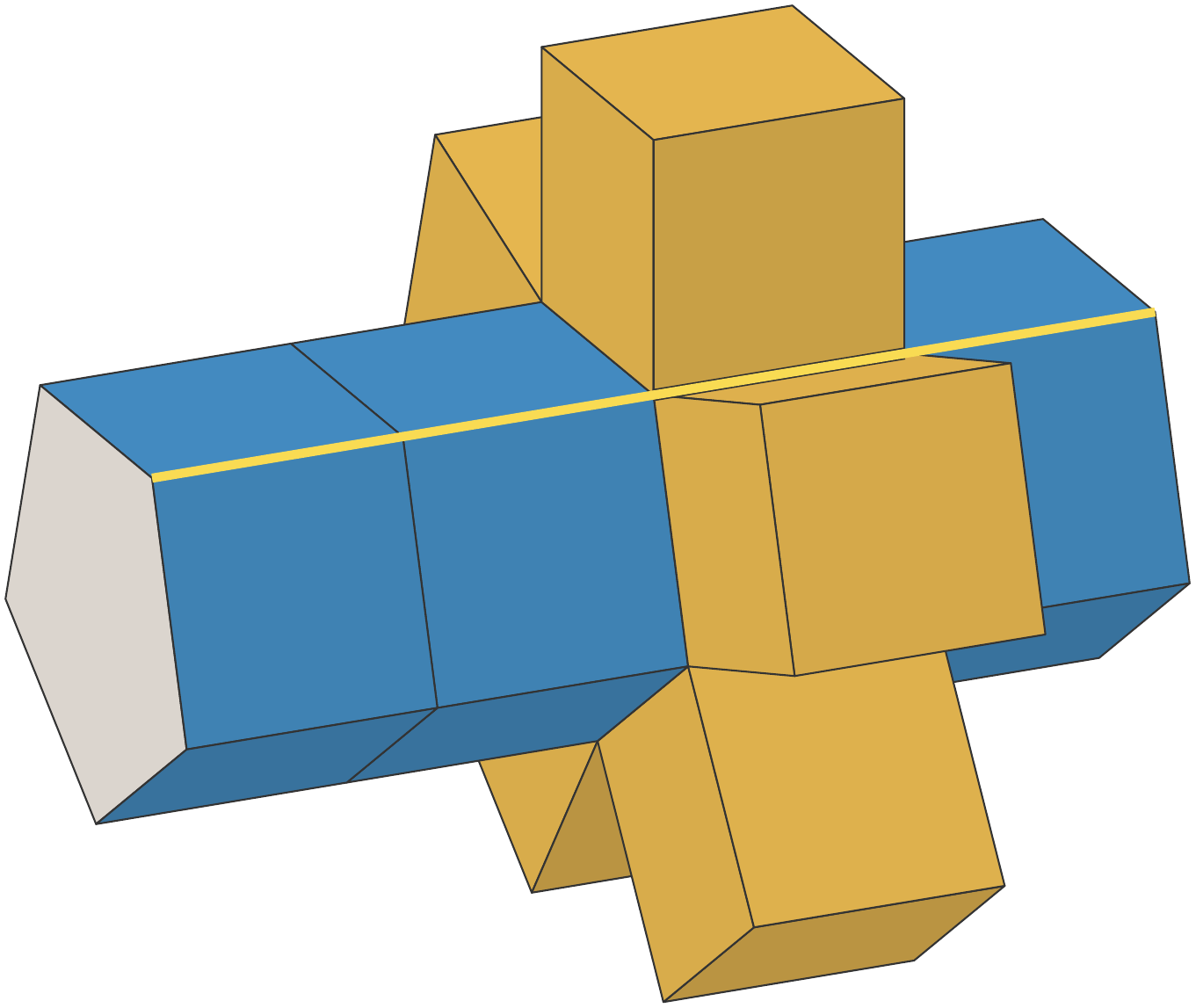}%
\familyview{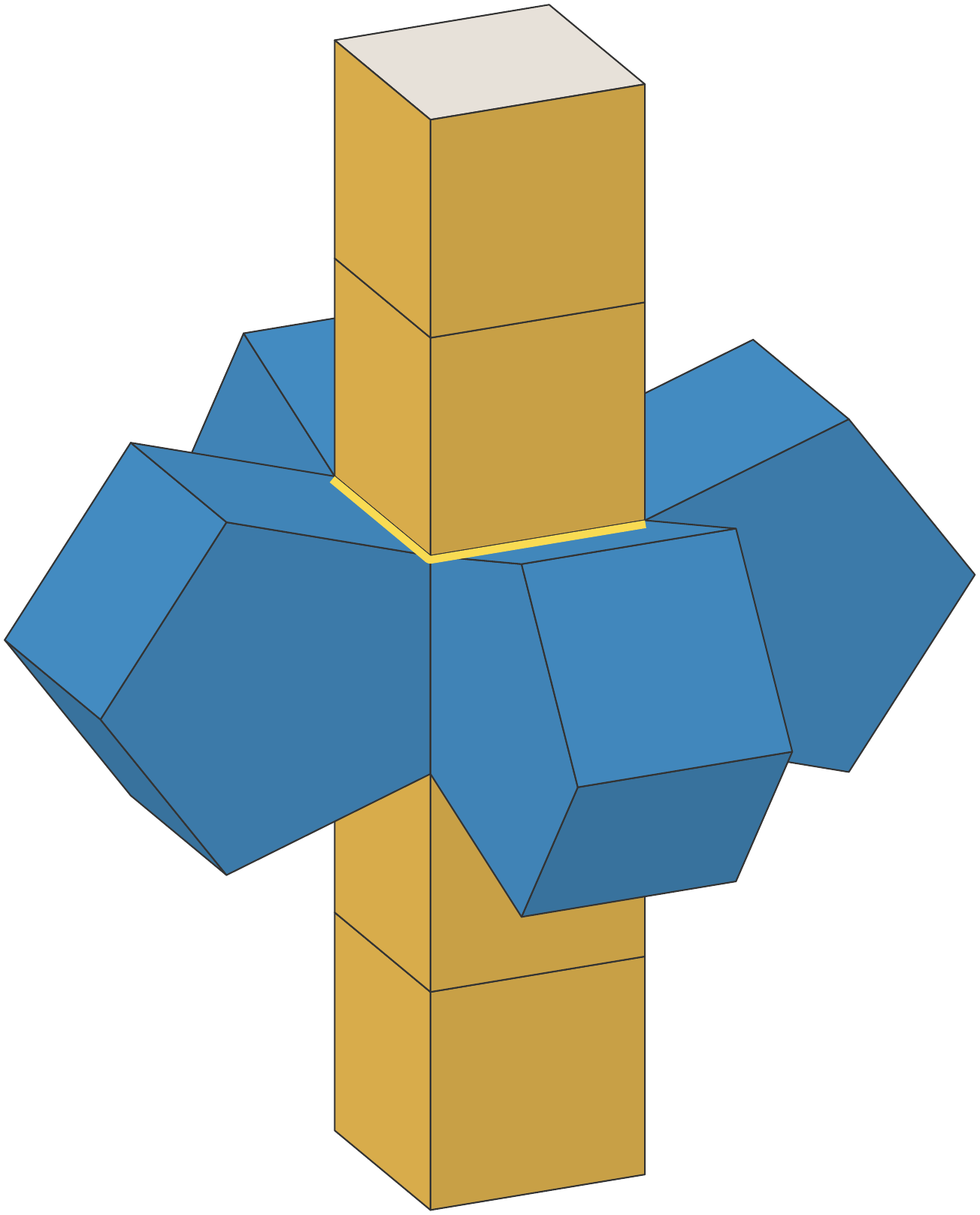}
\end{minipage}\hfill
\input{d4-pseudo-duoprism-figure}
\caption{Unfolded views of a duoprism and an augmented duoprism.}
\label{fig:aligned-families}\label{fig:pseudo-duoprism}
\end{figure}

The Cartesian product of two regular polygons is the uniform duoprism
\[
 \polyprod{p}{\{q\}},\qquad p,q\ge3.
\]
Its facets are $q$ prisms over $\{p\}$ and $p$ prisms over $\{q\}$.
In Figure~\ref{fig:aligned-families}(a) the yellow line follows one
lateral edge of each of the four pentagonal prisms. Together these
edges bound the \emph{transverse polygon}, a square.

\FloatBarrier

In Figure~\ref{fig:aligned-families}(b) a vertex added beyond a cube
facet of $\polyprod{5}{\{4\}}$ replaces the cube with six square pyramids.
Section~\ref{sec:four-d-proof} shows why sufficiently large $p$ rules
out such extra vertices.

\subsection{Twisted products}\label{sec:four-d-twisted-products}

\begin{figure}[htbp]
\vspace{0.5\baselineskip}
\centering
\begin{tikzpicture}[x=1cm,y=1cm,line cap=round,line join=round]
\definecolor{prismblue}{HTML}{236A98}
\definecolor{antiprismorange}{HTML}{B96720}
\path[use as bounding box] (-2.0,-2.30) rectangle (6.0,.25);
\begin{scope}[shift={(0.00000,0.00000)}]
\node[font=\footnotesize,align=center,anchor=south] at (0,-.14) {Triangle (K-2.1)\\ $1+2$};
\fill[black!3] (-0.65040,-1.86763) -- (1.00571,-1.49581) -- (0.44497,-1.25731) -- (-1.21114,-1.62913) -- cycle;
\draw[black!22,densely dashed,line width=.35pt] (-0.65040,-1.86763) -- (-1.21114,-1.62913) -- (0.44497,-1.25731) -- (1.00571,-1.49581);
\fill[black!3] (-1.00571,-0.86419) -- (0.65040,-0.49237) -- (0.44497,-0.40500) -- (-1.21114,-0.77682) -- cycle;
\draw[black!22,densely dashed,line width=.35pt] (-1.00571,-0.86419) -- (-1.21114,-0.77682) -- (0.44497,-0.40500) -- (0.65040,-0.49237);
\filldraw[fill=black!3,fill opacity=.55,draw=black!16,line width=.45pt] (-0.48378,-2.03034) -- (0.97037,-1.70386) -- (0.48378,-0.32966) -- (-0.97037,-0.65614) -- cycle;
\fill[black!8,opacity=.55] (-0.32726,-1.79508) -- (0.68256,-1.56836) -- (-0.17765,-0.67828) -- cycle;
\draw[antiprismorange,line width=1.05pt] (0.68256,-1.56836) -- (-0.17765,-0.67828);
\draw[antiprismorange,line width=1.05pt] (-0.17765,-0.67828) -- (-0.32726,-1.79508);
\fill[black,fill opacity=.03] (-0.44497,-1.95500) -- (1.21114,-1.58318) -- (1.00571,-1.49581) -- (-0.65040,-1.86763) -- cycle;
\draw[black!22,densely dashed,line width=.35pt] (-0.65040,-1.86763) -- (-0.44497,-1.95500) -- (1.21114,-1.58318) -- (1.00571,-1.49581);
\fill[black,fill opacity=.03] (-0.44497,-1.10269) -- (1.21114,-0.73087) -- (0.65040,-0.49237) -- (-1.00571,-0.86419) -- cycle;
\draw[black!22,densely dashed,line width=.35pt] (-1.00571,-0.86419) -- (-0.44497,-1.10269) -- (1.21114,-0.73087) -- (0.65040,-0.49237);
\draw[black!45,densely dashed,line width=.7pt] (-0.54942,-1.84495) -- (0.90472,-1.51848);
\draw[black!45,densely dashed,line width=.7pt] (-0.90472,-0.84152) -- (0.54942,-0.51505);
\draw[prismblue,line width=1.05pt] (-0.32726,-1.79508) -- (0.68256,-1.56836);
\filldraw[fill=black!55,draw=white,line width=.25pt] (-0.32726,-1.79508) circle (1.65pt);
\filldraw[fill=black!55,draw=white,line width=.25pt] (0.68256,-1.56836) circle (1.65pt);
\filldraw[fill=black!55,draw=white,line width=.25pt] (-0.17765,-0.67828) circle (1.65pt);
\node[text=prismblue,font=\footnotesize,fill=white,fill opacity=.85,text opacity=1,inner sep=.6pt] at (0.21927,-1.86710) {$P$};
\node[text=antiprismorange,font=\footnotesize,fill=white,fill opacity=.85,text opacity=1,inner sep=.6pt] at (0.38908,-0.99128) {$A$};
\node[text=antiprismorange,font=\footnotesize,fill=white,fill opacity=.85,text opacity=1,inner sep=.6pt] at (-0.44077,-1.21145) {$A$};
\end{scope}
\begin{scope}[shift={(4.00000,0.00000)}]
\node[font=\footnotesize,align=center,anchor=south] at (0,-.14) {Square (K-2.2)\\ $2+2$};
\fill[black!3] (-0.56621,-1.87558) -- (0.93913,-1.53761) -- (0.37949,-1.29957) -- (-1.12586,-1.63755) -- cycle;
\draw[black!22,densely dashed,line width=.35pt] (-0.56621,-1.87558) -- (-1.12586,-1.63755) -- (0.37949,-1.29957) -- (0.93913,-1.53761);
\fill[black!3] (-0.93913,-0.82239) -- (0.56621,-0.48442) -- (0.37949,-0.40500) -- (-1.12586,-0.74297) -- cycle;
\draw[black!22,densely dashed,line width=.35pt] (-0.93913,-0.82239) -- (-1.12586,-0.74297) -- (0.37949,-0.40500) -- (0.56621,-0.48442);
\filldraw[fill=black!3,fill opacity=.55,draw=black!16,line width=.45pt] (-0.41476,-2.02348) -- (0.90701,-1.72673) -- (0.41476,-0.33652) -- (-0.90701,-0.63327) -- cycle;
\fill[black!8,opacity=.55] (-0.27249,-1.80963) -- (0.64541,-1.60355) -- (0.27249,-0.55037) -- (-0.64541,-0.75645) -- cycle;
\draw[antiprismorange,line width=1.05pt] (0.64541,-1.60355) -- (0.27249,-0.55037);
\draw[antiprismorange,line width=1.05pt] (-0.64541,-0.75645) -- (-0.27249,-1.80963);
\fill[black,fill opacity=.03] (-0.37949,-1.95500) -- (1.12586,-1.61703) -- (0.93913,-1.53761) -- (-0.56621,-1.87558) -- cycle;
\draw[black!22,densely dashed,line width=.35pt] (-0.56621,-1.87558) -- (-0.37949,-1.95500) -- (1.12586,-1.61703) -- (0.93913,-1.53761);
\fill[black,fill opacity=.03] (-0.37949,-1.06043) -- (1.12586,-0.72245) -- (0.56621,-0.48442) -- (-0.93913,-0.82239) -- cycle;
\draw[black!22,densely dashed,line width=.35pt] (-0.93913,-0.82239) -- (-0.37949,-1.06043) -- (1.12586,-0.72245) -- (0.56621,-0.48442);
\draw[black!45,densely dashed,line width=.7pt] (-0.47442,-1.85497) -- (0.84735,-1.55822);
\draw[black!45,densely dashed,line width=.7pt] (-0.84735,-0.80178) -- (0.47442,-0.50503);
\draw[prismblue,line width=1.05pt] (-0.27249,-1.80963) -- (0.64541,-1.60355);
\draw[prismblue,line width=1.05pt] (0.27249,-0.55037) -- (-0.64541,-0.75645);
\filldraw[fill=black!55,draw=white,line width=.25pt] (-0.27249,-1.80963) circle (1.65pt);
\filldraw[fill=black!55,draw=white,line width=.25pt] (0.64541,-1.60355) circle (1.65pt);
\filldraw[fill=black!55,draw=white,line width=.25pt] (0.27249,-0.55037) circle (1.65pt);
\filldraw[fill=black!55,draw=white,line width=.25pt] (-0.64541,-0.75645) circle (1.65pt);
\node[text=prismblue,font=\footnotesize,fill=white,fill opacity=.85,text opacity=1,inner sep=.6pt] at (0.22808,-1.89198) {$P$};
\node[text=antiprismorange,font=\footnotesize,fill=white,fill opacity=.85,text opacity=1,inner sep=.6pt] at (0.63805,-1.01354) {$A$};
\node[text=prismblue,font=\footnotesize,fill=white,fill opacity=.85,text opacity=1,inner sep=.6pt] at (-0.22808,-0.46802) {$P$};
\node[text=antiprismorange,font=\footnotesize,fill=white,fill opacity=.85,text opacity=1,inner sep=.6pt] at (-0.63805,-1.34646) {$A$};
\end{scope}
\end{tikzpicture}
\caption{The regular transverse polygons.
K-numbers refer to Klitzing's segmentotope entries~\cite{klitzing}.}
\label{fig:phase-lines}
\end{figure}
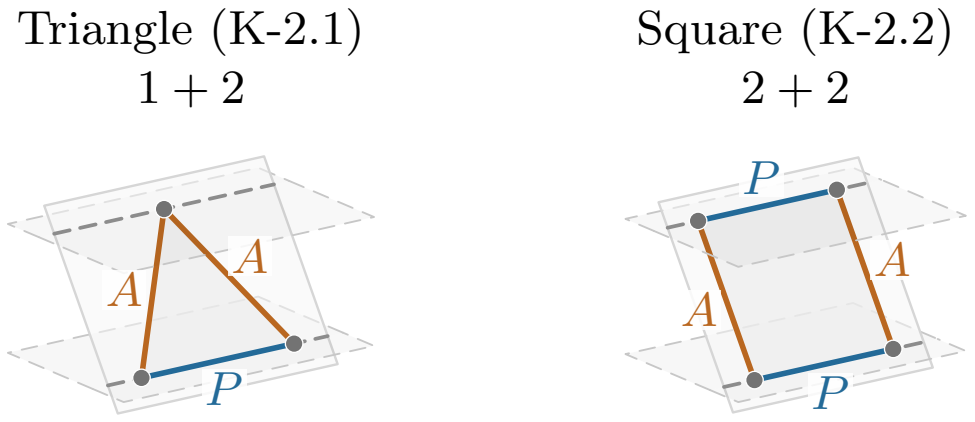

In $\twist{p}{\{q\}}$, the vertices of $\{q\}$ must lie on two
parallel \emph{phase lines}, one for each orientation of the $p$-gons.
Each line meets the circumcircle of $\{q\}$ at most twice, so
$\{q\}$ is an equilateral triangle or a square. In
Figure~\ref{fig:phase-lines} an edge along a phase line gives a prism
($P$), and an edge joining the lines gives an antiprism ($A$).

\begin{figure}[htbp]
\centering
\begin{minipage}[t]{.47\textwidth}
\centering\small
(a) Prism--biantiprism ring $\twist{5}{\{3\}}$\par\smallskip
\familyview{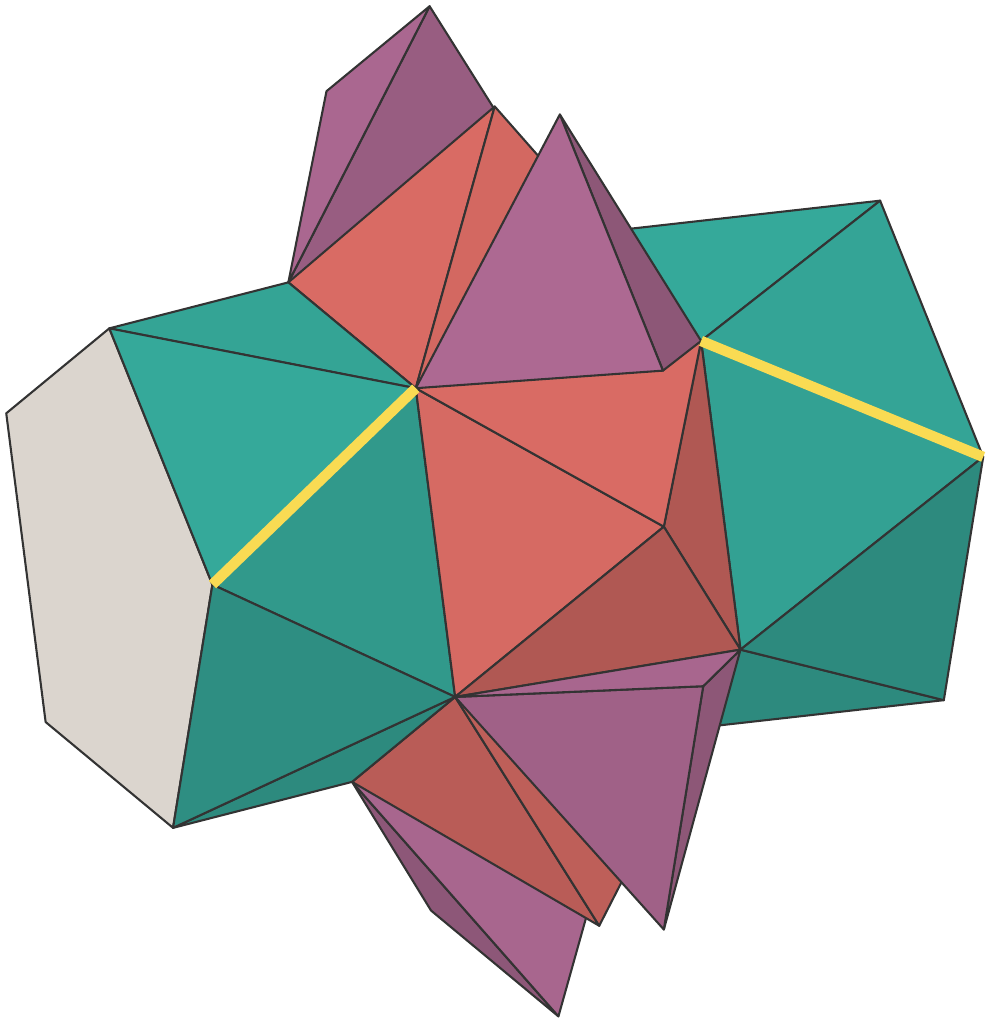}%
\familyview{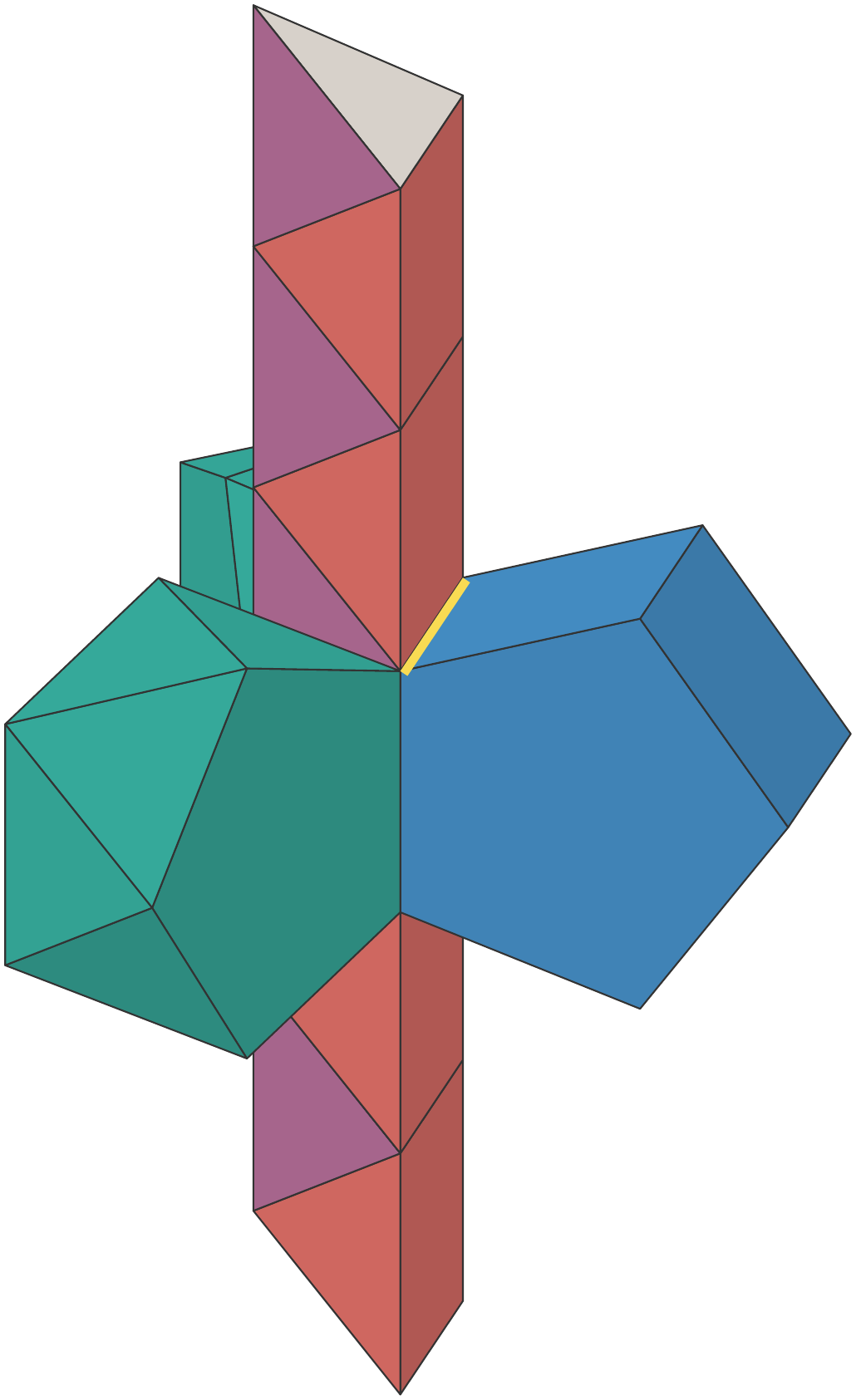}
\end{minipage}\hfill
\begin{minipage}[t]{.47\textwidth}
\centering\small
(b) Antiprism prism $\twist{5}{\{4\}}=A_5\times\unitsegment$\par\smallskip
\familyview{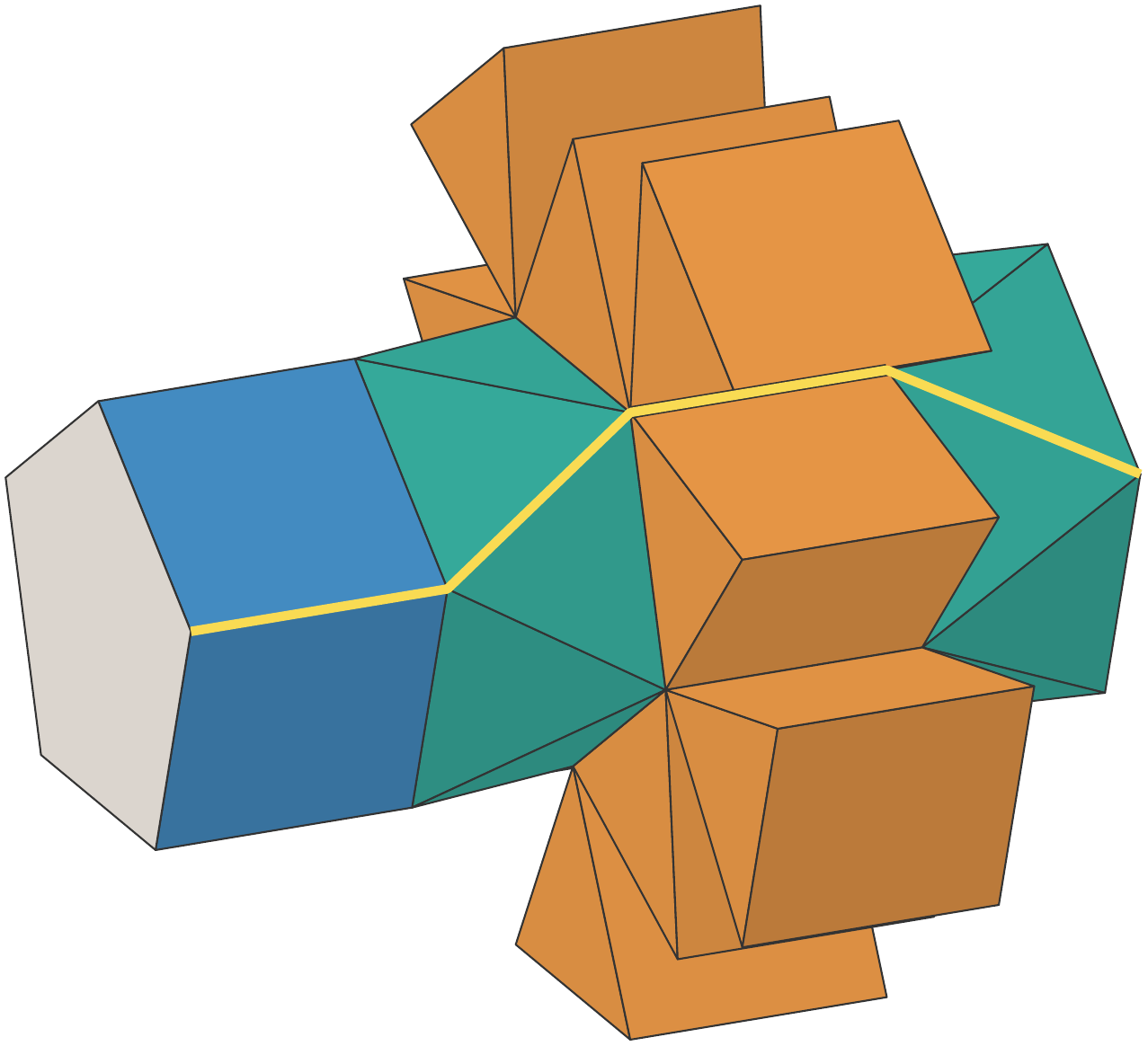}%
\familyview{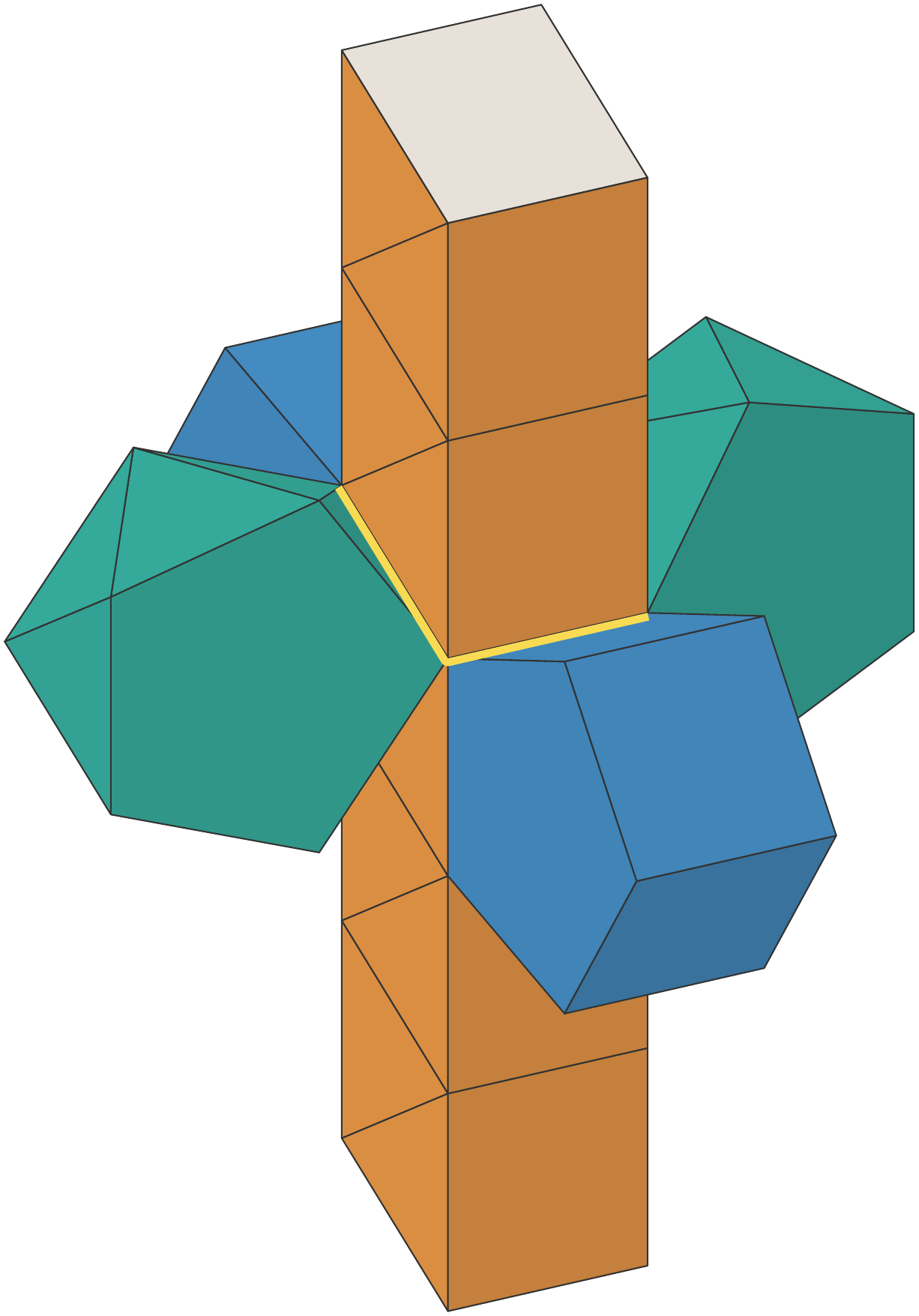}
\end{minipage}
\caption{Unfolded views of the two twisted families.}
\label{fig:twisted-families}
\end{figure}

Both families exist for every $p\ge3$. The yellow lines in
Figure~\ref{fig:twisted-families} trace the transverse triangle and
square for $p=5$.

\FloatBarrier

\paragraph{Prism--biantiprism rings.}
In $\twist{p}{\{3\}}$, the three edges of the triangle give one
$p$-prism and two $p$-antiprisms.
The other facets are $p$ square pyramids and $p$ tetrahedra.
The square pyramids make this product nonuniform.
Klitzing calls it a $p$-gonal $p$-antiprismatic
wedge~\cite[entry~4.174]{klitzing} or an
\emph{antifastegium}~\cite{klitzing-catalog}.

\paragraph{Antiprism prisms.}
In $\twist{p}{\{4\}}$, two $p$-prisms alternate with two $p$-antiprisms.
The other facets are $2p$ triangular prisms. Write the square as
$\{4\}=\unitsegment\times\unitsegment$, with opposite edges as the
two levels. The twisted product acts on the first segment and leaves
the second unchanged, giving the uniform antiprism prism
\[
 \twist{p}{\{4\}}=\twist*{p}{\unitsegment\times\unitsegment}
 =(\twist{p}{\unitsegment})\times\unitsegment=A_p\times\unitsegment.
\]

\subsection{Classification and finite exceptions}

\begin{maintheorem}[The dimension-$4$ classification]\label{thm:main}
For all sufficiently large $p$, every unit-edge convex regular-faced
$4$-polytope with a $p$-gonal $2$-face is congruent to one of
\[
 \polyprod{p}{\{q\}}\quad(q\ge3),\qquad \twist{p}{\{3\}},\qquad \twist{p}{\{4\}}.
\]
Outside these three families there are only finitely many unit-edge
convex regular-faced $4$-polytopes, up to congruence.
\end{maintheorem}

\FloatBarrier

\section{The dimension-5 families and result}\label{sec:five-d-families}

In dimension $5$ the transverse polytope is a polyhedron $X_3$.
Each vertex of $X_3$ gives a $p$-gon, and each edge gives a prism or antiprism.

\subsection{Cartesian products}\label{sec:five-d-cartesian}
Each of the $108$ exceptional polyhedra $X_3$ gives a one-parameter
family
\[
 \polyprod{p}{X_3},\qquad p\ge3.
\]
The product is uniform exactly when $X_3$ is uniform, so the $16$
exceptional Platonic or Archimedean inputs
give uniform products and the $92$ Johnson solids give nonuniform ones.

When $X_3$ is a prism or antiprism, it contributes a second polygon
factor $\{q\}$. The two families are the prism over a duoprism and
the polygon--antiprism product,
\[
 \begin{aligned}
  \polyprod{p}{P_q}&=\polyprod{p}{\polyprod{q}{\unitsegment}},\\
  \polyprod{p}{A_q}&=\polyprod*{p}{\twist{q}{\unitsegment}},
 \end{aligned}
 \qquad p,q\ge3.
\]

\subsection{Twisted products}\label{sec:five-d-twists}
\begin{figure}[htbp]
\vspace{0.5\baselineskip}
\centering
\input{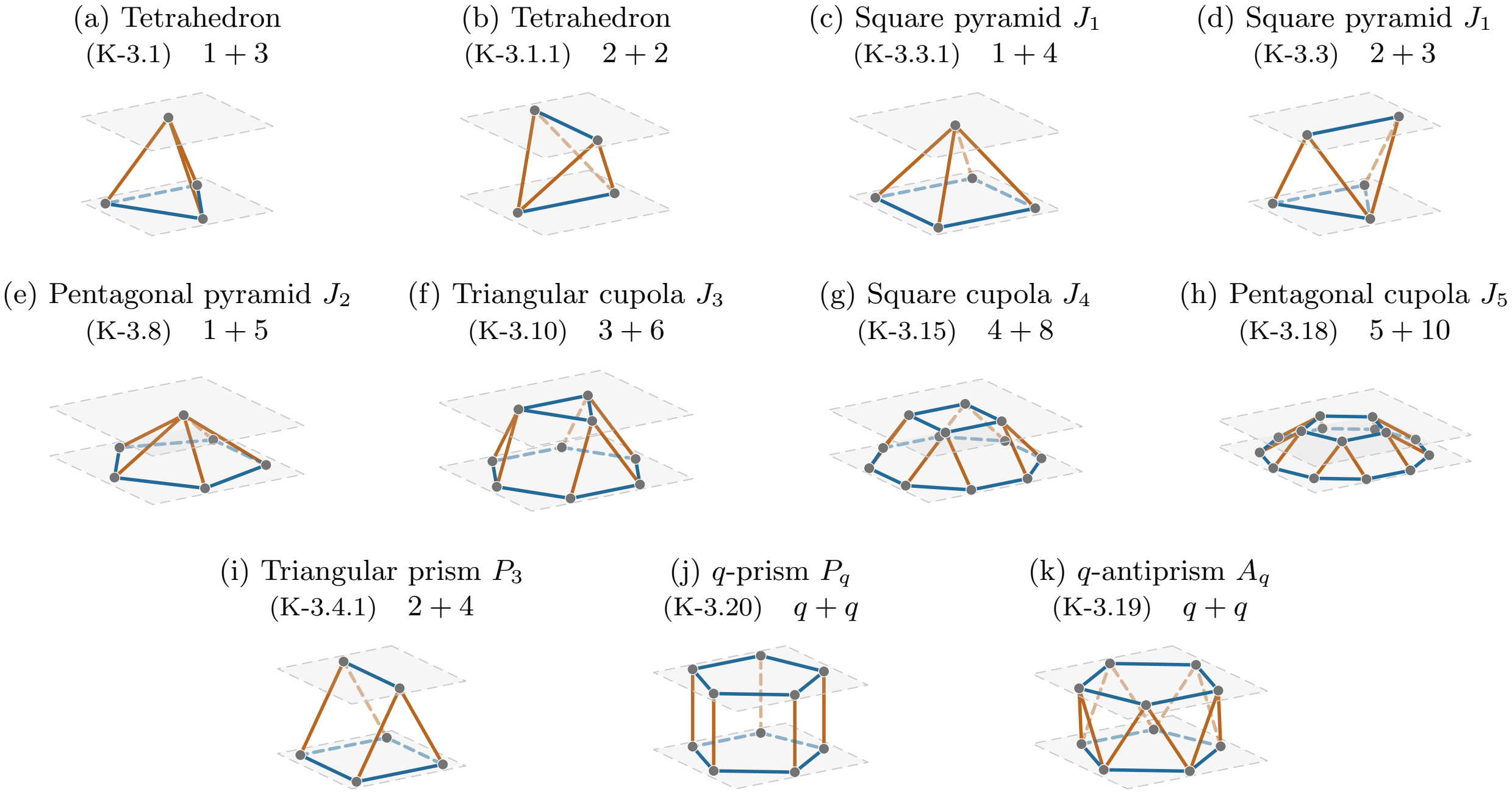}
\caption{Two-level marked polyhedra for the dimension-$5$ twisted families.
K-numbers refer to Klitzing's segmentotope entries~\cite{klitzing}.}
\label{fig:two-level-inputs}
\end{figure}

The phase lines of Figure~\ref{fig:phase-lines} become two parallel
\emph{phase planes} in dimension $5$. Figure~\ref{fig:two-level-inputs}
shows the marked polyhedra before compression. Blue edges lie in a
phase plane and give prisms ($P$). Orange edges join the planes and
give antiprisms ($A$).

\FloatBarrier

Panels (a)--(i) give nine one-parameter families, and panel~(k) gives
the two-parameter family of doubly twisted products.
The pentagonal pyramid (e) and pentagonal cupola (h) require $p\ge6$.
All other markings in Figure~\ref{fig:two-level-inputs} admit every $p\ge3$.

\paragraph{Exceptional polyhedra.}
Panels (a)--(h) show eight two-level markings of six exceptional
polyhedra. Each marked polyhedron $(E,\mathfrak m)$ gives a
one-parameter family
\[
 \twist[\mathfrak m]{p}{E}.
\]

\paragraph{Base markings of prisms and antiprisms.}
The base marking of the prism $P_q$ in panel (j) gives
\[
 \twist{p}{P_q}=\polyprod{q}{A_p}=\polyprod*{q}{\twist{p}{\unitsegment}}.
\]
This recovers the polygon--antiprism family of
Section~\ref{sec:five-d-cartesian} with $p$ and $q$ interchanged.

The base marking of the antiprism $A_q$ in panel (k) gives the
doubly twisted two-parameter family
\[
 \twist{p}{A_q}=\twist*{p}{\twist{q}{\unitsegment}},\qquad p,q\ge3.
\]
It is the convex hull of two parallel duoprisms, with both polygon
factors rotated by half a step in the second duoprism.

\paragraph{An additional marking of the triangular prism.}
The base marking of $P_3$ separates the two triangular bases
($3+3$, panel~(j) with $q=3$). The side marking $\mathfrak s$ separates
an edge from its opposite square face ($2+4$, panel~(i)).
In $P_3=\polyprod{3}{\unitsegment}$, this marking separates an edge of
the triangle from its opposite vertex. The twisted product therefore
acts on the triangle and leaves $\unitsegment$ unchanged, giving the
ninth one-parameter family of twisted products
\[
 \twist[\mathfrak s]{p}{P_3}=(\twist{p}{\{3\}})\times\unitsegment.
\]

There is no corresponding additional family for the square prism $P_4$.
Since it is a cube, its base and side markings are equivalent. Thus
\[
 \begin{aligned}
  (\twist{p}{\{4\}})\times\unitsegment
   &=\twist*{p}{\polyprod{4}{\unitsegment}}\\
   &=\polyprod*{4}{\twist{p}{\unitsegment}},
 \end{aligned}
\]
which is already included among the two-parameter families.

Of the markings in Figure~\ref{fig:two-level-inputs}, only the base
marking of $P_q$ in panel~(j) gives a uniform product. In general,
a twisted product is uniform exactly when its marked levels are the
bases of a unit right prism over a uniform polytope $Y$. In that case
$\twist*{p}{Y\times\unitsegment}=A_p\times Y$
(Corollary~\ref{cor:uniform-constructions}).

\paragraph{Previous work.}
In 2014, Gevaert listed most of the twisted families shown in
Figure~\ref{fig:two-level-inputs}~\cite{student91}. Several families also
appear in Klitzing's catalog~\cite{klitzing-catalog}. In 2022,
mr\_e\_man gave coordinates for the two orientations of the $p$-gons
and illustrated several examples in a diagram similar to
Figure~\ref{fig:two-level-inputs}~\cite{mr-e-man-twists}.

Klitzing's convex \emph{segmentotopes} satisfy the same two-level
condition. They must also be inscribed in a sphere.
However, in dimensions $2$ and $3$, every two-level CRF polytope is
inscribed, so the lists of two-level markings agree~\cite[entries 2.1--2.2 and 3.1--3.20]{klitzing}.
Proposition~\ref{prop:two-level-markings} establishes the completeness
of Figure~\ref{fig:two-level-inputs} and the restrictions on $p$.

\subsection{Classification and finite exceptions}

Section~\ref{sec:five-d-identify} derives this classification from
Theorem~\ref{thm:recursive-classification} and the inventory of marked polyhedra.
The \emph{direction plane} of a polygon is its affine plane translated
to the origin.

\begin{maintheorem}[The dimension-$5$ classification]\label{thm:five-d-classification}
For all sufficiently large $p$, every unit-edge convex regular-faced
$5$-polytope $Q$ with a $p$-gonal $2$-face is congruent to
$\polyprod{p}{X_3}$ or $\twist[\mathfrak m]{p}{X_3}$,
where $X_3$ is a unit-edge convex regular-faced polyhedron and, in the twisted
case, $\mathfrak m$ is a two-level marking admissible for $p$.
The threshold is independent of $X_3$ and its polygon sizes.

The three two-parameter families are obtained from $\unitsegment$ by
adjoining two polygons. Up to relabeling $p$ and $q$, the
cases with zero, one, and two twisted products are
\[
 \polyprod*{p}{\polyprod{q}{\unitsegment}},\qquad
 \polyprod*{p}{\twist{q}{\unitsegment}},\qquad
 \twist*{p}{\twist{q}{\unitsegment}}.
\]
If $Q$ contains sufficiently large polygons in two distinct direction planes,
then those planes are perpendicular and $Q$ belongs to one of these three families.

The $117$ one-parameter families are
\[
 \polyprod{p}{E},\qquad \twist[\mathfrak m]{p}{E},\qquad (\twist{p}{\{3\}})\times\unitsegment.
\]
The Cartesian products $\polyprod{p}{E}$ use all $108$ exceptional polyhedra in
$\mathcal E_3$. The twisted products $\twist[\mathfrak m]{p}{E}$ use their eight markings in
Figure~\ref{fig:two-level-inputs}(a)--(h). Panel~(i) gives $(\twist{p}{\{3\}})\times\unitsegment$.

Outside these $120$ families there are only finitely many
unit-edge convex regular-faced $5$-polytopes, up to congruence.
\end{maintheorem}

\FloatBarrier

\section{Recursive classification}\label{sec:recursive-families}

In every dimension we build the infinite families by successively
adjoining polygon factors to a starting polytope. Each step increases
the dimension by two, and the size of each polygon contributes one
parameter to the family.

\subsection{Repeated products and commutativity}\label{sec:repeated-products}

We can build the duoprism in Figure~\ref{fig:aligned-families}(a) by
adjoining a pentagon to a square or a square to a pentagon.
When can we reverse the order of construction if some products are
twisted, as in Section~\ref{sec:five-d-twists}?

A marking of $X_r$ extends to either product by giving every vertex
of the polygon over $x$ the level of $x$. For example, the marking
of $\unitsegment$ by its endpoints gives the base marking of both
$P_p$ and $A_p$. We call markings obtained in this way \emph{inherited}.
When the polygon has more than four sides, every two-level marking
of the product is inherited (Lemma~\ref{lem:marking-descent}).

\begin{proposition}[Interchange of polygon factors]\label{prop:interchange}
Consider a sequence of polygon products.
Suppose each twisted product uses a marking inherited from the
starting polytope $X_r$. If the sequence is admissible in one order,
it is admissible in every order with each marking attached to the same factor.
The resulting polytopes are congruent by an isometry matching the
corresponding polygon planes.
\end{proposition}

For two polygon factors the three identities are
\begin{align*}
 \polyprod*{p}{\polyprod{q}{X}}
   &=\polyprod*{q}{\polyprod{p}{X}},\\
 \twist*[\mathfrak m_1]{p}{\polyprod{q}{X}}
   &=\polyprod*{q}{\twist[\mathfrak m_1]{p}{X}},\\
 \twist*[\mathfrak m_1]{p}{\twist[\mathfrak m_2]{q}{X}}
   &=\twist*[\mathfrak m_2]{q}{\twist[\mathfrak m_1]{p}{X}}.
\end{align*}
Each $\mathfrak m_i$ denotes a marking of $X$ and its inherited
extension. The markings may coincide.

With inherited markings, the operations of adjoining polygon factors
commute. The twisted product itself is generally noncommutative.
For example, $\twist{3}{\{4\}}$
is uniform whereas $\twist{4}{\{3\}}$ is nonuniform
(Section~\ref{sec:four-d-twisted-products}).

To see why the order of construction is immaterial, follow two vertices of $X_r$ through
the successive compressions. If the marking puts them on opposite
levels, compression reduces their squared distance by an amount
depending only on the polygon size. Vertices on the same level
retain their distance.
These changes add in any order, and the rotations take place in
mutually perpendicular planes. Appendix~\ref{sec:general-templates}
gives the proof.

\subsection{Cores and infinite families}

Each family in the recursive classification starts from a fixed CRF
polytope, its \emph{core}. We fix the sequence of Cartesian and twisted
products and the marking of the core used for each twisted product.
Only the polygon sizes vary, subject to admissibility.

\begin{maintheorem}[Recursive classification]\label{thm:recursive-classification}
For all sufficiently large $p$, every unit-edge convex regular-faced
$d$-polytope $Q$ $(d\ge3)$ with a chosen $p$-gonal $2$-face is
congruent to one of
\[
 \polyprod{p}{X_{d-2}},\qquad \twist[\mathfrak m]{p}{X_{d-2}},
\]
where $X_{d-2}$ is a CRF $(d-2)$-face of $Q$ and the polygon factor
is parallel to the chosen face. In the twisted case, $\mathfrak m$
is a two-level marking of $X_{d-2}$ admissible for $p$.
The threshold depends only on $d$.

In each dimension, finitely many such infinite families account for
all but finitely many CRF $d$-polytopes, up to congruence.
\end{maintheorem}

\subsection{A lower bound on the cutoff}\label{sec:cutoff-growth}

The augmented duoprism in Figure~\ref{fig:aligned-families}(b)
generalizes to every dimension $d\ge4$. As $d$ increases, the pyramid
we add becomes shallower, allowing larger polygons.

\begin{proposition}\label{prop:cutoff-growth}
For $d\ge4$ and $3\le p\le\lfloor\pi\sqrt{2(d-2)}\rfloor$, there is a
CRF $d$-polytope with a $p$-gonal face and no Cartesian or twisted
polygon factor. Thus $N_d\ge\lfloor\pi\sqrt{2(d-2)}\rfloor$.
\end{proposition}

\begin{proof}
Let $\Delta_n$ be a regular unit-edge $n$-simplex. In
$\polyprod{p}{\unitsegment}\times\Delta_{d-3}$ the facet $F$ over
an edge $e$ of $\{p\}$ has squared circumradius
\[
 \frac14+\frac14+\frac{d-3}{2(d-2)}=1-\frac{1}{2(d-2)}.
\]
Place $z$ on the outward normal through the center of $F$ at height
$h=1/\sqrt{2(d-2)}$, a unit distance from every vertex of $F$.

In the polygon plane the segments from the endpoints of $e$ to the
projection of $z$ make an angle with $e$ smaller than the exterior angle,
\[
 \arctan(2h)<2h=\sqrt{\frac{2}{d-2}}\le\frac{2\pi}{p}.
\]
Thus the projection lies strictly inside the two neighboring supporting
half-planes. The remaining edge normals make larger angles with the
outward normal to $e$, so $z$ lies beyond $F$ alone.
Taking the convex hull with $z$ preserves the $p$-gons and adds only
equilateral triangles as new $2$-faces.

The degree of $z$ is $4(d-2)$, while each old vertex has degree at
most $d+1$. In either polygon product, simultaneous rotation of the
polygon fibers gives each vertex two neighbors of its own degree.
This rules out both products.
\end{proof}

\paragraph{Dimensions $4$ and $5$.}
The deca-augmented $5{,}20$-duoprism~\cite{augmented,klitzing-catalog}
has five $20$-gons. Its ten apices have degree $10$ and are pairwise
nonadjacent. All other vertices have degree $5$. In its product with
$\unitsegment$ the vertices of largest degree induce ten disjoint edges.
Thus $N_4\ge20$ and $N_5\ge20$.

\paragraph{Dimension $8$.}
The cutoff of $20$ reported in dimension $4$ is exceeded already in dimension $8$.
Augmenting $\polyprod{24}{\Delta_2}\times\Delta_4$ gives $N_8\ge24$.
The facet over an edge of the $24$-gon has squared circumradius
$1/4+1/3+2/5=59/60$, so $2h=1/\sqrt{15}<\tan(\pi/12)$.
The apex has degree $30$ and all other vertices have degree at most $9$.

\FloatBarrier

\section{Proof in dimension 4}\label{sec:four-d-proof}

We first prove the classification in dimension $4$. This result and
the classical classification of convex regular-faced polyhedra in
dimension $3$ give the two base cases for the inductive proof in
dimensions $d\ge5$.

\subsection{Proof outline in dimension 4}\label{sec:four-d-outline}

\begin{enumerate}
\setlength{\itemsep}{3pt}
\item \emph{Following a large polygonal base produces a ring.}
Choose a $p$-gonal face with $p>10$. By the Gr\"unbaum--Johnson theorem, each
facet containing it is a $p$-prism or $p$-antiprism. Passing through each
facet to its opposite base traces a closed chain called a \emph{$p$-ring}.
We call the ring \emph{aligned} if all its facets are prisms,
and \emph{twisted} if it contains antiprisms.

\item \emph{The polytope contains the ring hull.}
The facets of the polytope $Q$ that do not belong to the ring form
the ring's \emph{complement}. By convexity, $Q$ contains the
\emph{ring hull} $K$, the convex hull of the ring vertices.
As Figure~\ref{fig:aligned-families}(b) illustrates, $Q$ can have vertices outside $K$.
We show that this is impossible when $p$ is sufficiently large.

\item \label{step:ring-angles}\emph{Measure the excess, $E$, over a half-turn.}
We project $Q$ orthogonally onto a hyperplane perpendicular to a
lateral edge of a ring facet. The edge projects to the vertex of a
three-dimensional convex corner. The angles contributed by the
complementary facets total $\Sigma$, and their excess over a half-turn
is $E=\Sigma-\pi$.

\item \label{step:ring-bound}\emph{Convexity gives the upper bound $|E|<2\pi/p$.}
The angle contributed by the ring facet approaches $\pi$ as $p$
increases. Convexity forces the complementary angles to sum to nearly
$\pi$ as well, giving $|E|<2\pi/p$.

\item \label{step:ring-finite}\label{step:ring-gap}\emph{Finitely many possible angles give $|E|\ge\varepsilon$ if $E\ne0$.}
The exceptional polyhedra contribute only finitely many angles.
For sufficiently large $p$, so do the prisms and antiprisms in the
complement at the edge. Thus only finitely many sums $\Sigma<2\pi$
are possible, giving a fixed lower bound $\varepsilon>0$ on nonzero
values of $|E|$. Once $2\pi/p\le\varepsilon$, the two bounds force
$E=0$ at every lateral edge of the ring.

\item \label{step:ring-completion}\emph{Zero excess determines the completion.}
Zero excess forces $Q=K$ and makes a loop of lateral edges bound a
regular transverse polygon $\{q\}$. In the aligned case this gives
$\polyprod{p}{\{q\}}$. In the twisted case the vertices of the polygon
lie on two parallel lines, so it must be a triangle or a square,
giving $\twist{p}{\{3\}}$ or $\twist{p}{\{4\}}$, respectively.

\item \label{step:ring-exceptions}\emph{Only finitely many polytopes lie outside the three families.}
Outside these three families, polygon sizes are bounded. The
three-dimensional classification then leaves finitely many possible facet shapes.
The finite-facet lemma in Appendix~\ref{sec:finiteness} then gives
finitely many exceptional polytopes.
\end{enumerate}

\subsection{Rings through polygonal bases}\label{sec:tubes}

Starting from a $p$-gonal face, we ask which full-dimensional convex
regular-faced $4$-polytopes $Q$ can contain it when $p$ is large.
Each facet of $Q$ is a convex polyhedron with regular faces. For $p>10$,
Gr\"unbaum--Johnson's polygon restriction~\cite[Theorem 2]{grunbaum-johnson}
requires every facet containing the $p$-gon to be $P_p$ or $A_p$.

The height $h_p=h(A_p)$ of the $p$-antiprism satisfies
\begin{equation}\label{eq:heights}
 h_p^2=1-\frac1{2(1+c_p)},\qquad c_p=\cos\frac\pi p.
\end{equation}

The intrinsic dihedral angle at an edge is measured inside the facet $F$
between its two incident faces. At a base edge it is $\pi/2$ in a prism
and greater than $\pi/2$ in an antiprism, where the lateral triangle slopes
outward. At a lateral edge the angle is
\begin{equation}\label{eq:lateral-angles}
 \alpha_F=
 \begin{cases}
   \pi-2\pi/p & \text{if } F=P_p,\\
   \pi-2\arctan(\tan t/h_p) & \text{if } F=A_p,
 \end{cases}
 \qquad t=\frac{\pi}{2p}.
\end{equation}
A projection along the lateral edge gives the antiprism formula
(Appendix~\ref{sec:five-d-excess}).
By~\eqref{eq:heights}, $h_p>1/2$, so $\tan t/h_p<2\tan t<\tan(2t)$.
Thus~\eqref{eq:lateral-angles} gives
\begin{equation}\label{eq:lateral-comparison}
 0<\pi-\alpha_F\le\frac{2\pi}{p}.
\end{equation}

A $p$-ring is a cyclic sequence of at least $3$ distinct
$p$-prism or $p$-antiprism facets joined through their polygonal bases,
entering and leaving each facet through different bases. We call it
\emph{aligned} if every facet is a prism and \emph{twisted} otherwise.

\begin{figure}[H]
\centering
\input{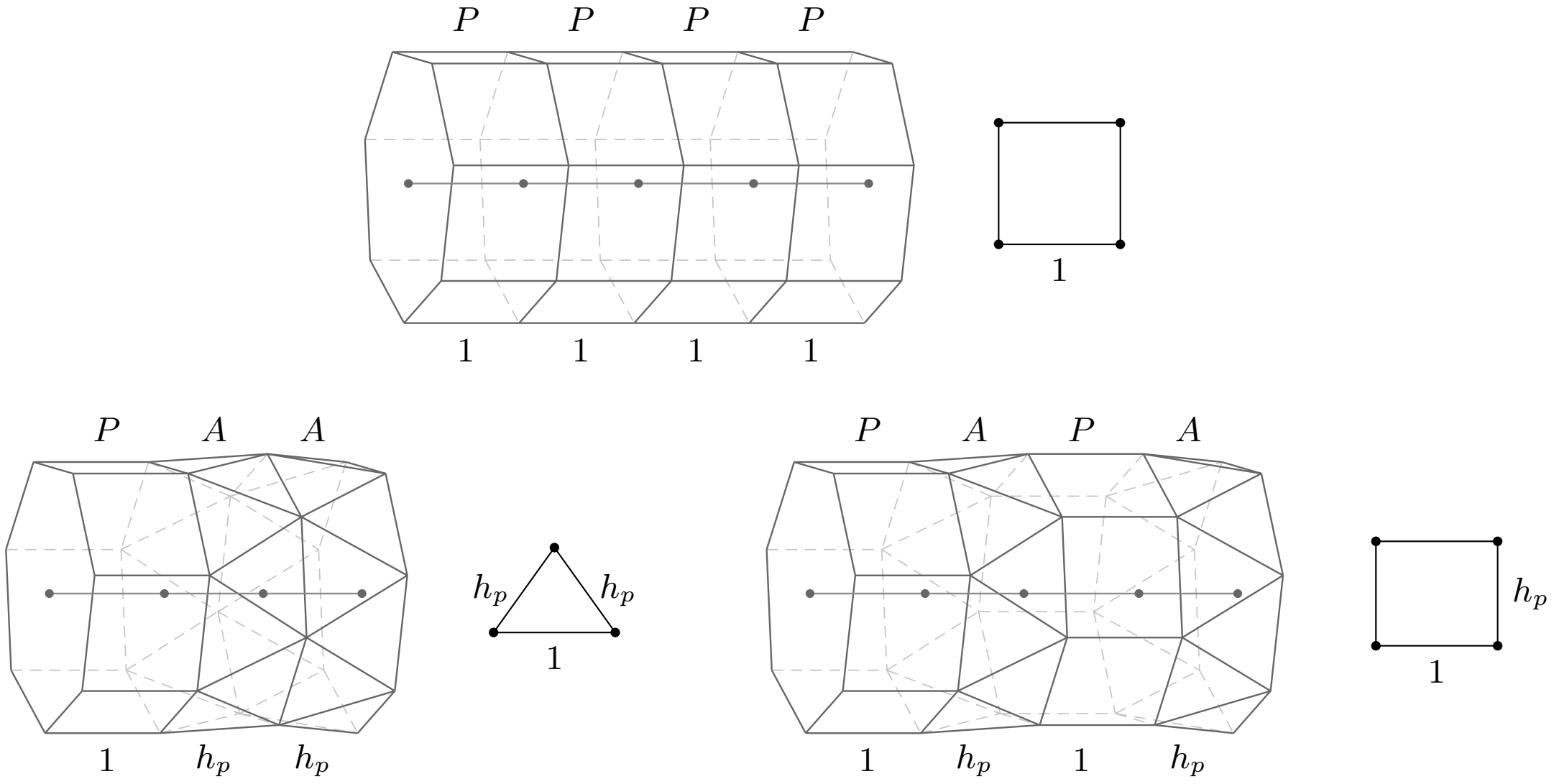}
\begin{tikzpicture}[x=1.12cm,y=1.12cm,font=\footnotesize,
  rear edge/.style={draw=black!23,densely dashed,line width=.32pt},
  front edge/.style={draw=black!60,line width=.45pt},
  center line/.style={draw=black!45,line width=.45pt}]
\pgfmathsetmacro{\hp}{sqrt(1-1/(2*(1+cos(180/7))))}
\begin{scope}[shift={(2.95,3.37)}]
  \fourprisms
\end{scope}
\begin{scope}[shift={(8.30,3.37)}]
  \coordinate (b0) at (-.5,-.5);
  \coordinate (b1) at (.5,-.5);
  \coordinate (b2) at (.5,.5);
  \coordinate (b3) at (-.5,.5);
  \draw (b0)--node[below] {$1$} (b1)--(b2)--(b3)--cycle;
  \foreach \i in {0,...,3} \fill (b\i) circle (1.25pt);
\end{scope}
\threering
\begin{scope}[shift={(4.15,0)}]
  \coordinate (b0) at (-.5,-.32);
  \coordinate (b1) at (.5,-.32);
  \coordinate (b2) at (0,{sqrt(\hp*\hp-.25)-.32});
  \draw (b0)--node[below] {$1$} (b1)--node[right] {$h_p$} (b2)
    --node[left] {$h_p$} cycle;
  \foreach \i in {0,1,2} \fill (b\i) circle (1.25pt);
\end{scope}
\begin{scope}[shift={(6.25,0)}]
  \fourring
\end{scope}
\begin{scope}[shift={(11.4,0)}]
  \coordinate (b0) at (-.5,{-\hp/2});
  \coordinate (b1) at (.5,{-\hp/2});
  \coordinate (b2) at (.5,{\hp/2});
  \coordinate (b3) at (-.5,{\hp/2});
  \draw (b0)--node[below] {$1$} (b1)--node[right] {$h_p$} (b2)--(b3)--cycle;
  \foreach \i in {0,...,3} \fill (b\i) circle (1.25pt);
\end{scope}
\end{tikzpicture}
\caption{Unfolded $p$-rings, each beside its center polygon
in the perpendicular plane $M$. The dots mark the base centers. The two
end bases of each strip are identified.}
\label{fig:tubes}
\end{figure}

\begin{lemma}\label{lem:tube}
Following polygonal bases from a $p$-prism or $p$-antiprism, $p>10$,
gives a cycle of at least $3$ facets. Their bases lie in parallel
planes, and their centers follow the boundary of a convex polygon
in the orthogonal plane. A prism step has length $1$ and an
antiprism step has length $h_p$. Each base has one of two polygonal
alignments, preserved by a prism step and exchanged by an antiprism step.
\end{lemma}
\begin{proof}
Each $p$-gon is shared by exactly two facets, and each such facet has
two $p$-gonal bases. The neighbors across its two bases are distinct:
the bases together span the facet, while its intersection with another
facet is a proper face. Thus each facet has exactly two neighbors
across its bases. Following them gives a cycle of at least three facets,
since there are only finitely many facets.

The bases of each facet are parallel, and their centers differ by
a vector perpendicular to their direction plane. This propagates
around the ring. Let $L$ be the $2$-dimensional direction plane
parallel to all polygonal bases, and let $M=L^\perp$. After translating
one base center to the origin, all base centers lie in $M$.
Thus $\R^4=L\oplus M$: $L$ describes directions within a base, and
$M$ describes the positions of the bases' centers (Figure~\ref{fig:tubes}).
The centers are
$b_1,\ldots,b_m\in M$. Each ring facet's supporting hyperplane
projects to a supporting line through $b_j,b_{j+1}$.
Successive lines are distinct, since distinct facets cannot have
the same supporting hyperplane. Their intersection makes $b_j$
an extreme point of the center hull. The centers are distinct:
distinct polygonal faces cannot have the same affine span.
Thus the cycle follows the edges of the convex center polygon
\[
 B=\conv\{b_1,\ldots,b_m\}.
\]
Here $\conv$ denotes the convex hull.

A prism step preserves the polygon's alignment in $L$. An antiprism
step rotates it by $\pi/p$ modulo $2\pi/p$, so there are two
possible alignments, or \emph{phases}. Along any closed path the
number of phase changes is even. In particular, a ring has an even
number of antiprism steps.
\end{proof}

Once a ring is given, the geometric conclusions of Lemma~\ref{lem:tube}
hold for every $p\ge3$. The restriction $p>10$ is used only to force
a ring from a single prism or antiprism facet.

Choose the same vertex position on every base of a given phase. When both
phases occur, choose their positions so that a lateral antiprism edge
joins them. Following the chosen vertices around the ring gives a closed
loop of unit lateral edges. It projects onto the boundary of $B$,
with a step of length $1$ within a phase and $h_p$ between phases.
Figure~\ref{fig:tubes} shows the center polygon $B$ in the projection.
In an aligned ring $B$ is therefore equilateral, and the loop is a
translate of $\partial B$. In a twisted
ring planarity of the loop is a further condition. For sufficiently large
$p$, the angle comparison below will show that it bounds a regular transverse
$2$-face.

\subsubsection{The complement of the ring}\label{sec:ring-complement}

\begin{figure}[H]
\centering
\begin{minipage}[t]{.39\linewidth}
\centering\small (a) Aligned ring hull $K=\polyprod{5}{\{4\}}$\par\smallskip
\familynet{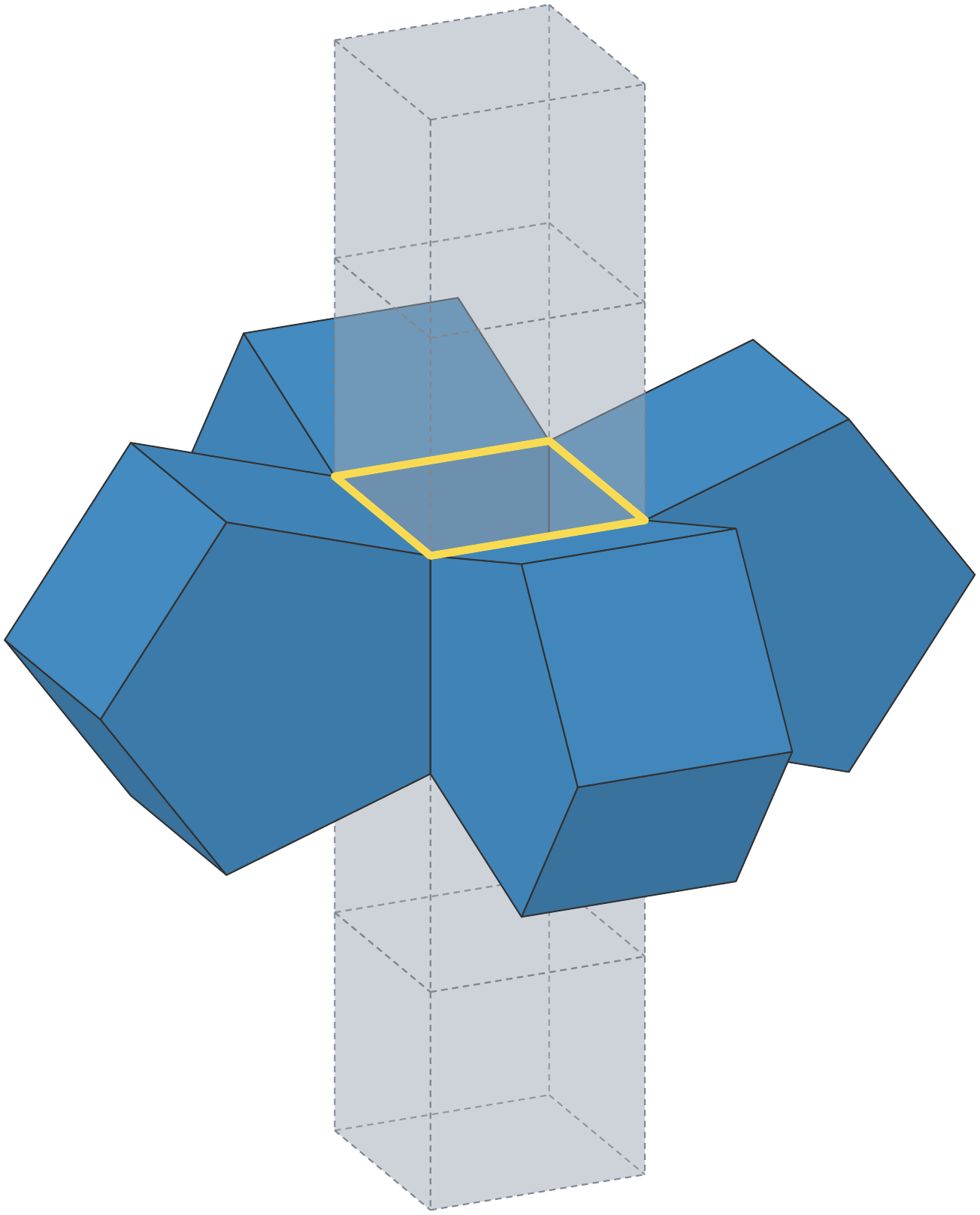}
\end{minipage}%
\begin{minipage}[t]{.39\linewidth}
\centering\small (b) Twisted ring hull $K=A_5\times\unitsegment$\par\smallskip
\familynet{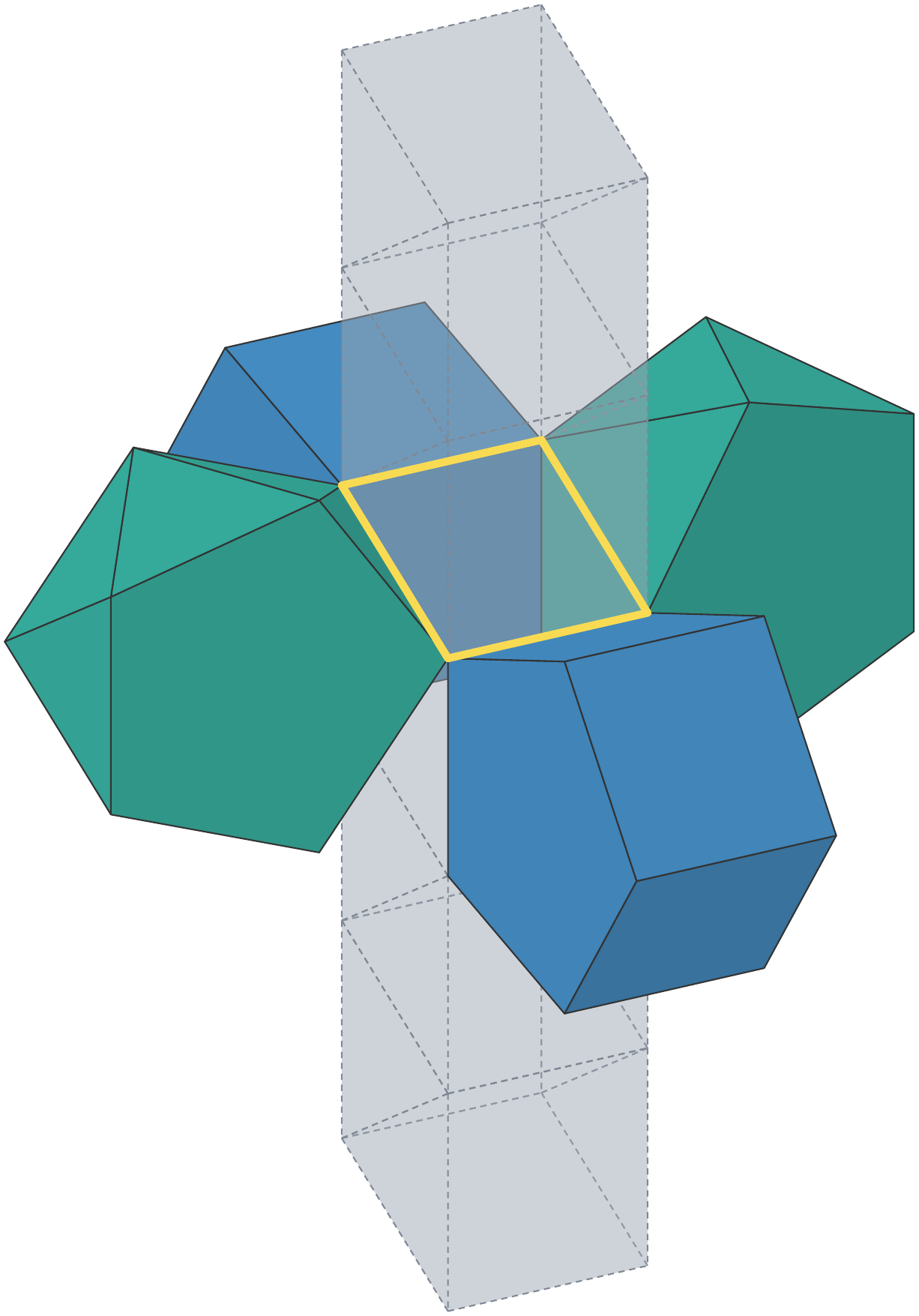}
\end{minipage}
\caption{Unfolded boundaries of an aligned ring hull and a twisted ring
hull. Dashed outlines mark facets outside the ring.}
\label{fig:ring-hulls}
\end{figure}

Writing $\mathcal R$ for the ring and $K$ for its convex hull, we have
$\mathcal R\subseteq K\subseteq Q$.
The hull is full-dimensional because its affine hull contains the base
directions $L$ and the centers spanning $M$. Thus every ring facet is
also a facet of $K$.
In both polytopes the interface between the ring and its complement
consists of the lateral squares and triangles of the ring, with their edges and vertices (Figure~\ref{fig:ring-hulls}).
In the augmented example of Figure~\ref{fig:aligned-families}(b), $K$
is the duoprism in panel~(a), and the new apex lies outside it.

\FloatBarrier

\subsection{Comparing angles at a lateral edge}
\label{sec:ring-comparison}\label{sec:angle-budget}\label{sec:geometry}

We will show that at every lateral edge of the ring the complementary
angles sum to within $2\pi/p$ of a half-turn.

Let $e$ be a lateral edge of any ring facet $F$ and take a slice
perpendicular to $e$ through its midpoint $O$.
Near $O$, each polygonal face containing $e$ meets the slice in a
ray, and each incident facet meets it in a planar \emph{wedge} between
two rays. The wedges bound a three-dimensional convex corner.
Only $F$ among the ring facets contains $e$. Its wedge has unit bounding
rays $r_1,r_2$ and angle $\alpha_F$. The other wedges form a
\emph{complementary chain} from $r_1$ to $r_2$. Write $\Sigma$ for
the sum of their intrinsic dihedral angles at $e$.

\begin{figure}[H]
\centering
\definecolor{ringblue}{HTML}{A8CDE2}
\definecolor{chaincoral}{HTML}{EEA08C}
\definecolor{hullgray}{HTML}{CCD4DA}
\def\ringangle{108}
\tikzset{comparison/.style={font=\footnotesize,line join=round,line cap=round},
  wedge/.style={draw=black!70,line width=.5pt},
  tag/.style={inner sep=2pt}, heading/.style={font=\small},
  facet/.style={align=center,inner sep=1pt}}
\definecolor{loopyellow}{HTML}{F9DB53}
\tikzset{ring/.style={draw=black!72,line width=.4pt}}
\tikzset{hull/.style={draw=black!60,line width=.42pt,dash pattern=on 1.8pt off 1.3pt}}
\def\prismdetail{%
\def\detailunit{.00685cm}
\begin{tikzpicture}[x=\detailunit,y=-\detailunit,line join=round,line cap=round]
\coordinate (A) at (459.68,481.43);
\coordinate (B) at (653.68,449.30);
\coordinate (C) at (740.32,521.26);
\coordinate (D) at (546.32,553.39);
\foreach \v in {A,B,C,D}{
  \coordinate (\v-bot) at ($(\v)+(0,197.31)$);
  \coordinate (\v-top) at ($(\v)-(0,197.31)$);
}

\path[ring,fill={rgb,255:red,102;green,160;blue,202}]
  (A) -- (B) -- (B-bot) -- (A-bot) -- cycle;
\path[ring,fill={rgb,255:red,67;green,139;blue,193}]
  (A) -- (377.29,352.03) -- (571.29,319.89) -- (B) -- cycle;
\path[ring,fill={rgb,255:red,64;green,131;blue,182}]
  (326.37,469.36) -- (377.29,671.28) -- (A-bot) -- (A) --
  (377.29,352.03) -- cycle;

\draw[hull] (A-top) -- (B-top) -- (C-top) -- (D-top) -- cycle;
\foreach \v in {A,B,C,D} \draw[hull] (\v-top) -- (\v);
\draw[hull] (B) -- (C) -- (D) -- (A);
\draw[hull] (B-bot) -- (C-bot) -- (D-bot) -- (A-bot);
\foreach \v in {C,D} \draw[hull] (\v) -- (\v-bot);
\draw[black!60,line width=2.2pt] (B)--(C)--(D)--(A);
\draw[black,line width=3.1pt] (A)--(B);
\draw[loopyellow,line width=1.6pt] (A)--(B)--(C)--(D)--cycle;
\path (A)--(B) node[pos=.70,below=3.8pt,font=\footnotesize] {$e$};
\end{tikzpicture}}
\definecolor{cubeyellow}{HTML}{F7D872}
\begin{tikzpicture}[comparison]
\def\radius{1.40}
\def\sector#1#2#3{%
  \path[wedge,fill=#1] (0,0)--(#2:\radius)
    arc[start angle=#2,end angle=#3,radius=\radius]--cycle;}
\def\ringwedge#1#2{%
  \sector{#1}{-90-#2}{-90}
  \node[facet] at ({-90-#2/2}:.82) {$\alpha_F$};
  \node[tag] at (-90:1.63) {$r_1$};
  \node[tag] at ({270-#2}:1.66) {$r_2$};}
\def\defect#1#2{%
  \node[tag,chainend] at (#1:1.66) {$r_2$};
  \draw[black!60] (#1:.65) arc[start angle=#1,end angle=270-#2,radius=.65];
  \node[tag] at ({(#1+270-#2)/2}:1.04) {$\kappa_Q$};
  \fill (0,0) circle[radius=1.1pt];}
\tikzset{chainend/.style={}}
\node[heading] at (0,2.37) {(a) Lateral edge $e$};
\node[heading] at (4.9,2.37) {(b) Duoprism};
\node[heading] at (9.8,2.37) {(c) Augmented duoprism};
\node[inner sep=0pt] at (0,0) {\prismdetail};

\begin{scope}[xshift=4.9cm]
  \ringwedge{ringblue}{\ringangle}
  \sector{cubeyellow!65}{-90}{0}
  \sector{cubeyellow!85}{0}{90}
  \draw[black!65] (0,-.20)--(.20,-.20)--(.20,.20)--(0,.20);
  \defect{90}{\ringangle}
  \node[heading,anchor=base] at (0,-2.15) {$\Sigma=\pi$};
\end{scope}

\begin{scope}[xshift=9.8cm]
  \pgfmathsetmacro{\baseAngle}{atan(sqrt(2))}
  \pgfmathsetmacro{\endAngle}{2*\baseAngle}
  \ringwedge{ringblue}{\ringangle}
  \sector{cubeyellow!65}{-90}{0}
  \sector{chaincoral!85}{0}{\baseAngle}
  \sector{chaincoral}{\baseAngle}{\endAngle}
  \draw[black!65] (0,-.20)--(.20,-.20)--(.20,0);
  \draw[black!65,densely dashed] (0,0)--(90:1.72);
  \draw[black!70] (90:1.65) arc[start angle=90,end angle=\endAngle,radius=1.65];
  \node[tag] at ({(90+\endAngle)/2}:1.93) {$E$};
  \tikzset{chainend/.style={xshift=-.22cm}}
  \defect{\endAngle}{\ringangle}
  \node[heading,anchor=base] at (0,-2.15) {$\Sigma=\pi+E$};
\end{scope}
\end{tikzpicture}
\caption{A lateral edge and two possible completions.}
\label{fig:comparison-wedges}
\end{figure}
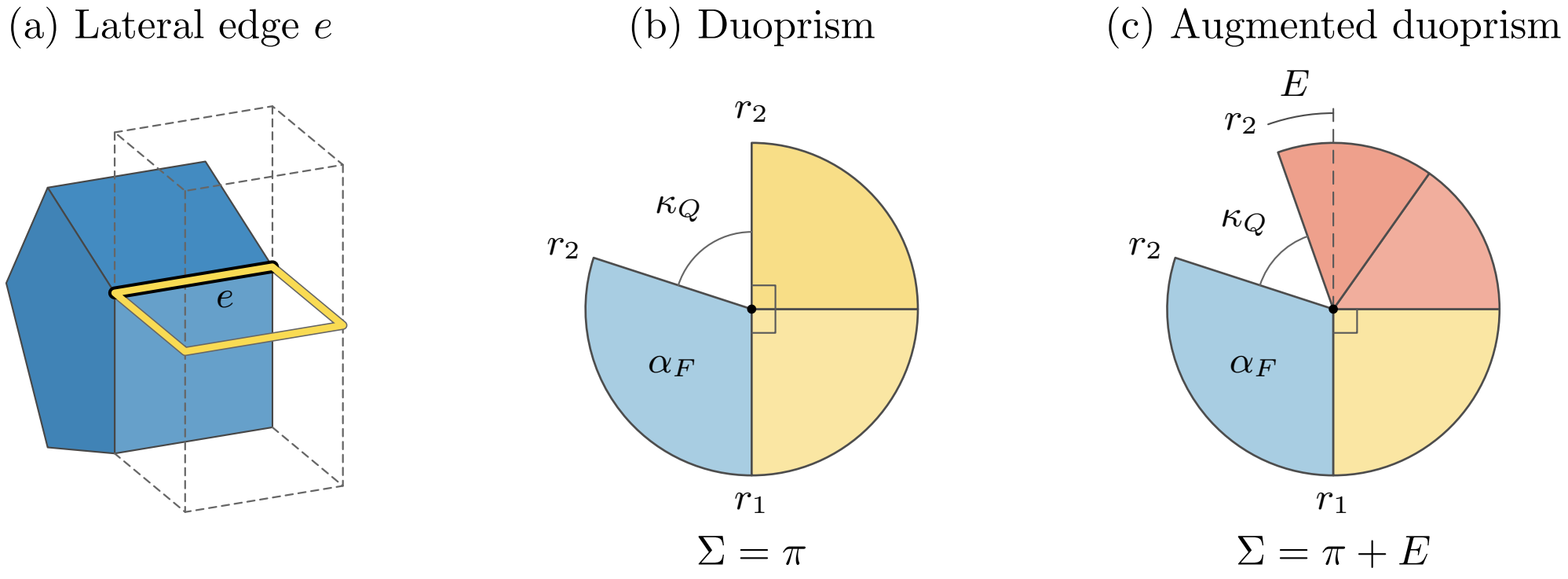

Unfolding the wedges in cyclic order gives the \emph{edge star}
(Figure~\ref{fig:comparison-wedges}). Cutting along $r_2$ leaves two
copies of this ray separated by the angular defect $\kappa_Q$.
We call $E=\Sigma-\pi$ the \emph{signed excess} over a half-turn.

By the strict triangle inequality for the face angles of a three-dimensional
convex corner, $\Sigma>\alpha_F$. On the other hand, the angular defect
$\kappa_Q=2\pi-\alpha_F-\Sigma$ is positive~\cite[\S1.5, formula~(3)]{alexandrov}.
Thus
\begin{equation}\label{eq:chain-distance}
 \alpha_F<\Sigma<2\pi-\alpha_F.
\end{equation}
By \eqref{eq:lateral-comparison} and \eqref{eq:chain-distance},
\begin{equation}\label{eq:edge-defect}
 |E|<\pi-\alpha_F\le\frac{2\pi}{p}.
\end{equation}

\subsection{Finitely many possible complementary angles}\label{sec:gaps}

We show that for sufficiently large $p$ all complementary angles
belong to a finite set independent of $p$.
The $108$ exceptional polyhedra contribute only
finitely many intrinsic dihedral angles. The remaining facets are
$q$-prisms or $q$-antiprisms, and $q$ can be small even when $p$ is large.

For any fixed threshold $T_4$, the facets with $q<T_4$ add only finitely
many angles to the set. We choose $T_4$ so that, once $p\ge T_4$, the
presence of even one facet with $q\ge T_4$ in a complementary chain
forces the chain to consist of two right angles (Lemma~\ref{lem:large-ring-edge}).

For $n$-prisms and $n$-antiprisms the base angles are at least $\pi/2$ and the
lateral angles are at least $\pi-2\pi/n\ge\pi/3$ by~\eqref{eq:lateral-comparison}.
Consequently there is a constant $\mu>0$ such that every intrinsic
facet angle is at least $\mu$. Choose an integer $T_4>10$ such that
\begin{equation}\label{eq:large-angles}
 \frac{2\pi}{T_4}<\frac{\mu}{2}.
\end{equation}

\begin{lemma}[Large facets at lateral ring edges]\label{lem:large-ring-edge}
Let $p\ge T_4$ and let $e$ be a lateral edge of a ring facet $F$.
If a facet of the complement at $e$ contains a $q$-gon with $q\ge T_4$,
then $F$ is a prism and the complementary chain consists of two
transverse $q$-prisms whose angles sum to $\pi$.
\end{lemma}
\begin{proof}
An edge shared by two prisms or antiprisms can be lateral in both,
lateral in one and a base edge in the other, or a base edge in both.

Suppose a facet of the complement at $e$ contains a $q$-gon with
$q\ge T_4$. It is $P_q$ or $A_q$. Since both $p$ and $q$ are at least
$T_4$, \eqref{eq:lateral-comparison} and \eqref{eq:large-angles} give
a lateral angle greater than $\pi-\mu/2$ in each facet. They cannot share
an edge lateral to both, since a third facet contributes at least $\mu$
and the sum would exceed $2\pi$, contrary to~\eqref{eq:chain-distance}.

Since $e$ is lateral in the ring facet, it must be a base edge of the
second facet. Across the $q$-gonal base containing $e$ lies another
$P_q$ or $A_q$, also in the complement because the ring facet's two
faces at $e$ are squares or triangles.

Now $e$ is a base edge of both complementary facets, so their angles
sum to at least $\pi$. Together with the ring angle, they leave less than
$\mu/2$ for any further facet. Thus these two facets form the entire
complementary chain, one at each lateral face of the ring facet.

At a ring prism those faces are squares, so both neighbors are
$q$-prisms. Each contributes $\pi/2$, giving $\Sigma=\pi$.
At a ring antiprism the faces are triangles, so both neighbors would
be $q$-antiprisms. On either shared triangle, each antiprism uses two
of the three edges as lateral edges. The two pairs overlap, contradicting
the lateral-edge bound above.
\end{proof}

\subsection{The finite-angle gap forces zero excess}

The following observation applies in every dimension.

\begin{lemma}[Finite-angle gap]\label{lem:finite-angle-gap}
Let $\mathcal W$ be a fixed nonempty finite set of positive angles.
If a complementary chain has angles in $\mathcal W$ and sum $\Sigma<2\pi$, then
\[
 \Sigma=\pi\qquad\text{or}\qquad |\Sigma-\pi|\ge\varepsilon
\]
for some $\varepsilon>0$ depending only on $\mathcal W$.
\end{lemma}
\begin{proof}
Put $\mu_0=\min\mathcal W$. A sum of angles from $\mathcal W$ below
$2\pi$ has fewer than $2\pi/\mu_0$ terms, so the set $\mathcal S$ of
such sums is finite. We may take
\begin{equation}\label{eq:epsilon}
 \varepsilon=\min\bigl(\{\mu_0\}\cup
                \{|s-\pi|:s\in\mathcal S,\ s\ne\pi\}\bigr)>0.
\end{equation}
\end{proof}

In dimension $4$, take $\mathcal W$ to be the intrinsic dihedral angles
of the exceptional polyhedra and of $P_q,A_q$ with $q<T_4$.
For $p\ge T_4$, every complementary angle belongs to $\mathcal W$ by
Lemma~\ref{lem:large-ring-edge}, since $\pi/2$ already occurs in the cube.
Choose an integer
\begin{equation}\label{eq:cutoff}
 N\ge\max\{T_4,2\pi/\varepsilon\}.
\end{equation}
For $p\ge N$, \eqref{eq:edge-defect} gives $|E|<2\pi/p\le\varepsilon$.
Thus the finite-angle gap forces $\Sigma=\pi$ at every lateral edge
of every ring facet.

\subsection{The three completions}\label{sec:completion}\label{sec:transverse}

We now use the equality $\Sigma=\pi$ to show that the loop of lateral
edges bounds a face of $Q$ and that $Q=K$. Choose a prism $F$ in an
aligned ring or an antiprism $F$ in a twisted ring, and let $e$ be a
lateral edge of $F$.

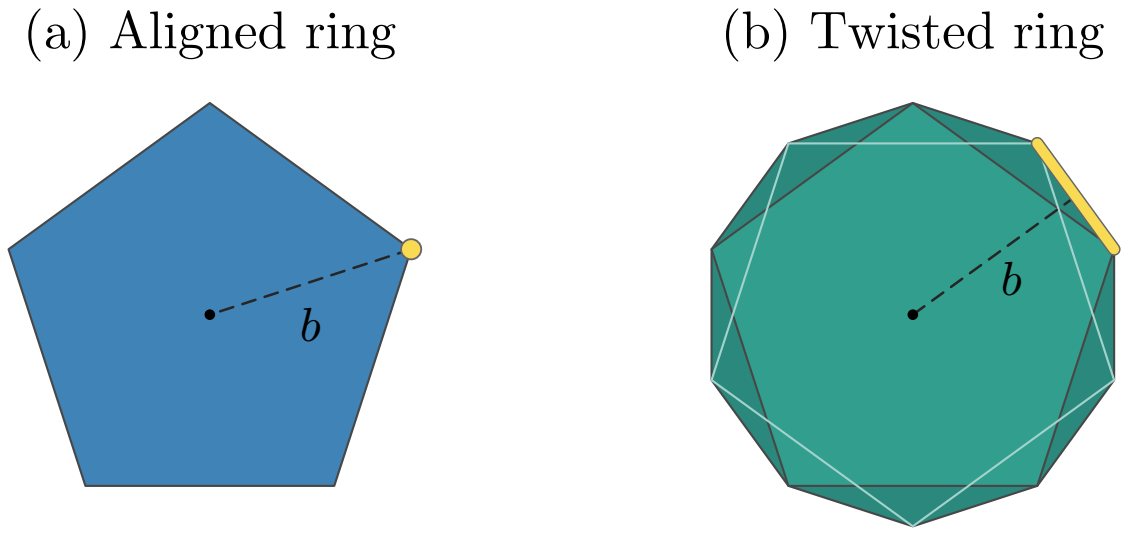
\begin{figure}[H]
\centering
\definecolor{ringblue}{HTML}{A8CDE2}
\definecolor{chaincoral}{HTML}{EEA08C}
\definecolor{hullgray}{HTML}{CCD4DA}
\def\ringangle{108}
\tikzset{comparison/.style={font=\footnotesize,line join=round,line cap=round},
  wedge/.style={draw=black!70,line width=.5pt},
  tag/.style={inner sep=2pt}, heading/.style={font=\small},
  facet/.style={align=center,inner sep=1pt}}
\definecolor{loopyellow}{HTML}{F9DB53}
\tikzset{ring/.style={draw=black!72,line width=.4pt}}
\tikzset{hull/.style={draw=black!60,line width=.42pt,dash pattern=on 1.8pt off 1.3pt}}
\def\prismdetail{%
\def\detailunit{.00685cm}
\begin{tikzpicture}[x=\detailunit,y=-\detailunit,line join=round,line cap=round]
\coordinate (A) at (459.68,481.43);
\coordinate (B) at (653.68,449.30);
\coordinate (C) at (740.32,521.26);
\coordinate (D) at (546.32,553.39);
\foreach \v in {A,B,C,D}{
  \coordinate (\v-bot) at ($(\v)+(0,197.31)$);
  \coordinate (\v-top) at ($(\v)-(0,197.31)$);
}

\path[ring,fill={rgb,255:red,102;green,160;blue,202}]
  (A) -- (B) -- (B-bot) -- (A-bot) -- cycle;
\path[ring,fill={rgb,255:red,67;green,139;blue,193}]
  (A) -- (377.29,352.03) -- (571.29,319.89) -- (B) -- cycle;
\path[ring,fill={rgb,255:red,64;green,131;blue,182}]
  (326.37,469.36) -- (377.29,671.28) -- (A-bot) -- (A) --
  (377.29,352.03) -- cycle;

\draw[hull] (A-top) -- (B-top) -- (C-top) -- (D-top) -- cycle;
\foreach \v in {A,B,C,D} \draw[hull] (\v-top) -- (\v);
\draw[hull] (B) -- (C) -- (D) -- (A);
\draw[hull] (B-bot) -- (C-bot) -- (D-bot) -- (A-bot);
\foreach \v in {C,D} \draw[hull] (\v) -- (\v-bot);
\draw[black!60,line width=2.2pt] (B)--(C)--(D)--(A);
\draw[black,line width=3.1pt] (A)--(B);
\draw[loopyellow,line width=1.6pt] (A)--(B)--(C)--(D)--cycle;
\path (A)--(B) node[pos=.70,below=3.8pt,font=\footnotesize] {$e$};
\end{tikzpicture}}
\definecolor{endgreen}{RGB}{50,158,142}
\begin{tikzpicture}[comparison,
    bisector/.style={draw=black!85,line width=.48pt,dash pattern=on 2.6pt off 1.8pt}]
\def\rad{1.40}
\node[heading] at (0,1.85) {(a) Aligned ring};
\node[heading] at (4.65,1.85) {(b) Twisted ring};
\def\basepentagon{(90:\rad)--(18:\rad)--(-54:\rad)--(-126:\rad)--(162:\rad)--cycle}
\path[ring,fill={rgb,255:red,64;green,131;blue,182}] \basepentagon;
\draw[bisector] (18:\rad)--(0,0) node[midway,below=1pt] {$b$};
\fill (0,0) circle[radius=1pt];
\filldraw[draw=black!60,line width=.35pt,fill=loopyellow] (18:\rad) circle[radius=1.9pt];
\begin{scope}[xshift=4.65cm]
  \path[ring,fill={rgb,255:red,42;green,137;blue,124}]
    (90:\rad) \foreach \j in {1,...,9} {--({90-36*\j}:\rad)} --cycle;
  \path[ring,fill=endgreen] \basepentagon;
  \draw[rotate=36,draw=white!55!endgreen,line width=.4pt] \basepentagon;
  \coordinate (mid) at ($(18:\rad)!.5!(54:\rad)$);
  \draw[bisector] (mid)--(0,0) node[midway,below right,inner sep=1pt] {$b$};
  \fill (0,0) circle[radius=1pt];
  \draw[black!60,line width=2.45pt] (18:\rad)--(54:\rad);
  \draw[loopyellow,line width=1.9pt] (18:\rad)--(54:\rad);
\end{scope}
\end{tikzpicture}
\caption{End-on views for $p=5$. The loop projects to a vertex in (a) and a decagon side in (b).}
\label{fig:ring-end-on}
\end{figure}

\paragraph{The end-on view.}
First project the ring onto the polygon plane $L$
(Figure~\ref{fig:ring-end-on}). In an aligned ring the entire loop
through $e$ projects to one vertex of the regular $p$-gon. Let $b$
point from this vertex toward the center. In a twisted ring the two
phases alternate around a regular $2p$-gon. The loop projects onto one
side of this polygon, the image of $e$. Let $b$ point from the midpoint
of this side toward the center.

In either case $b$ lies in $L$ and is perpendicular to every displacement
along the loop.

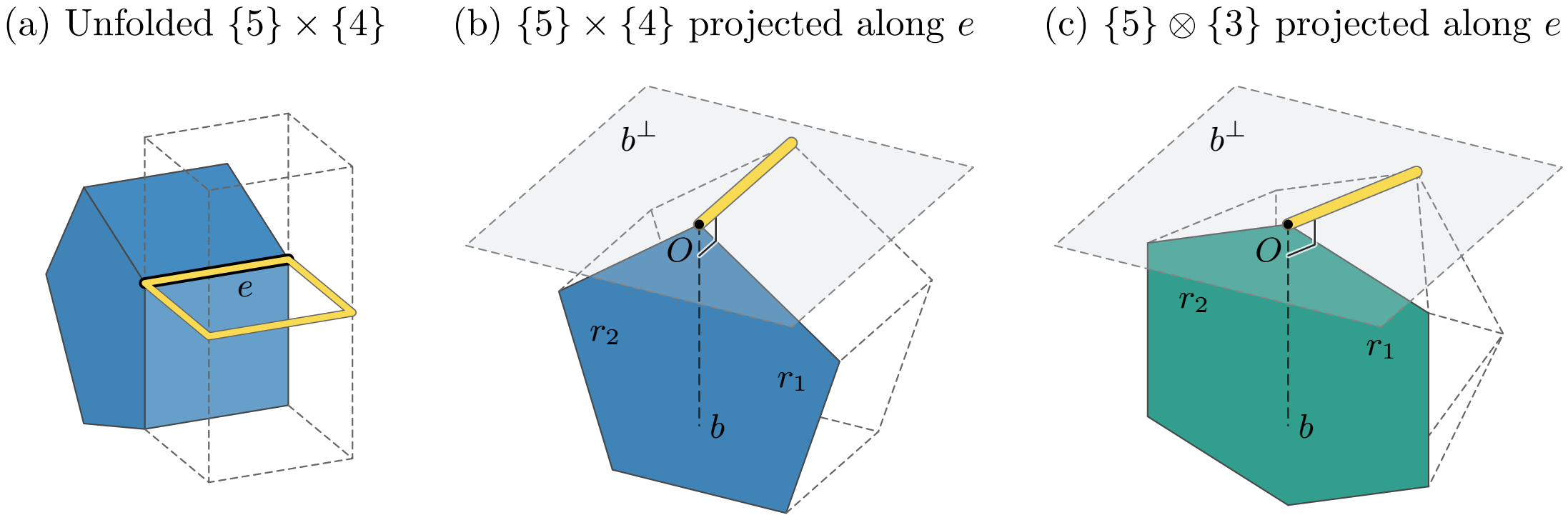
\begin{figure}[H]
\centering
\definecolor{ringblue}{HTML}{A8CDE2}
\definecolor{chaincoral}{HTML}{EEA08C}
\definecolor{hullgray}{HTML}{CCD4DA}
\def\ringangle{108}
\tikzset{comparison/.style={font=\footnotesize,line join=round,line cap=round},
  wedge/.style={draw=black!70,line width=.5pt},
  tag/.style={inner sep=2pt}, heading/.style={font=\small},
  facet/.style={align=center,inner sep=1pt}}
\definecolor{loopyellow}{HTML}{F9DB53}
\tikzset{ring/.style={draw=black!72,line width=.4pt}}
\tikzset{hull/.style={draw=black!60,line width=.42pt,dash pattern=on 1.8pt off 1.3pt}}
\def\prismdetail{%
\def\detailunit{.00685cm}
\begin{tikzpicture}[x=\detailunit,y=-\detailunit,line join=round,line cap=round]
\coordinate (A) at (459.68,481.43);
\coordinate (B) at (653.68,449.30);
\coordinate (C) at (740.32,521.26);
\coordinate (D) at (546.32,553.39);
\foreach \v in {A,B,C,D}{
  \coordinate (\v-bot) at ($(\v)+(0,197.31)$);
  \coordinate (\v-top) at ($(\v)-(0,197.31)$);
}

\path[ring,fill={rgb,255:red,102;green,160;blue,202}]
  (A) -- (B) -- (B-bot) -- (A-bot) -- cycle;
\path[ring,fill={rgb,255:red,67;green,139;blue,193}]
  (A) -- (377.29,352.03) -- (571.29,319.89) -- (B) -- cycle;
\path[ring,fill={rgb,255:red,64;green,131;blue,182}]
  (326.37,469.36) -- (377.29,671.28) -- (A-bot) -- (A) --
  (377.29,352.03) -- cycle;

\draw[hull] (A-top) -- (B-top) -- (C-top) -- (D-top) -- cycle;
\foreach \v in {A,B,C,D} \draw[hull] (\v-top) -- (\v);
\draw[hull] (B) -- (C) -- (D) -- (A);
\draw[hull] (B-bot) -- (C-bot) -- (D-bot) -- (A-bot);
\foreach \v in {C,D} \draw[hull] (\v) -- (\v-bot);
\draw[black!60,line width=2.2pt] (B)--(C)--(D)--(A);
\draw[black,line width=3.1pt] (A)--(B);
\draw[loopyellow,line width=1.6pt] (A)--(B)--(C)--(D)--cycle;
\path (A)--(B) node[pos=.70,below=3.8pt,font=\footnotesize] {$e$};
\end{tikzpicture}}
\def\cornerprojection#1{%
\def\viewangle{28}
\begin{tikzpicture}[comparison,baseline=(O),
  x={({1.82cm*cos(\viewangle)},{-1.82cm*sin(\viewangle)*sin(28)})},
  y={({1.82cm*sin(\viewangle)},{1.82cm*cos(\viewangle)*sin(28)})},
  z={(0cm,{1.82cm*cos(28)})},
  marking/.style={line width=.48pt,draw=black!85}]
\coordinate (O) at (0,0,0);
\def\xx{.8090169944}
\ifnum#1=0
  \def\zz{.5877852523}
  \coordinate (T) at (0,1,0);
\else
  \def\zz{.3090169944}
  \coordinate (T) at (\zz,\xx,0);
\fi
\coordinate (R) at (\xx,0,-\zz);
\coordinate (L) at (-\xx,0,-\zz);
\ifnum#1=0
  \coordinate (B) at (.5,0,-1.538841769);
  \coordinate (A) at (-.5,0,-1.538841769);
  \draw[hull] ($(L)+(T)$)--($(A)+(T)$)--($(B)+(T)$);
  \draw[hull] (A)--($(A)+(T)$);
  \path[ring,fill={rgb,255:red,64;green,131;blue,182}]
    (O)--(R)--(B)--(A)--(L)--cycle;
  \draw[hull] (B)--($(B)+(T)$)--($(R)+(T)$);
  \draw[hull] (L)--($(L)+(T)$)--(T)--($(R)+(T)$)--(R);
\else
  \coordinate (A) at (-\xx,0,-1.309016994);
  \coordinate (B) at (\xx,0,-1.309016994);
  \coordinate (D) at (0,0,-1.618033989);
  \coordinate (G) at (\xx,\xx,-\xx);
  \coordinate (H) at ($(D)+(T)$);
  \coordinate (J) at ($(A)+(T)$);
  \coordinate (K) at ($(L)+(T)$);
  \draw[hull] (T)--(G)--(H)--(J)--(K)--cycle;
  \draw[hull] (K)--(L) (A)--(J) (D)--(H) (B)--(H);
  \draw[hull] (T)--(R)--(G)--(B);
  \path[ring,fill={rgb,255:red,50;green,158;blue,142}]
    (O)--(R)--(B)--(D)--(A)--(L)--cycle;
\fi
\path[fill=hullgray,fill opacity=.27,draw=black!48,line width=.4pt,
      dash pattern=on 2pt off 1.5pt]
  (-.94,-.76,0)--(.94,-.76,0)--(.94,1.20,0)--(-.94,1.20,0)--cycle;
\node at (-.64,.56,0) {$b^\perp$};
\draw[marking,dash pattern=on 2.6pt off 1.8pt] (O)--(0,0,-1.16)
  node[right,inner sep=2.5pt] {$b$};
\pgfmathsetmacro{\alongloop}{.18/sqrt(1-#1/4)}
\coordinate (step) at (0,0,-.18);
\coordinate (foot) at ($(O)!\alongloop!(T)$);
\draw[marking,preaction={draw=white,opacity=.75,line width=1.4pt}] (step)--($(step)+(foot)$)--(foot);
\draw[draw=black!55,line width=3.3pt] (O)--(T);
\draw[loopyellow,line width=2.6pt] (O)--(T);
\fill (O) circle[radius=1.25pt];
\node[below left,inner sep=1.2pt,yshift=-2.2pt] at (O) {$O$};
\node at (.54,0,{-\zz*.67-.41}) {$r_1$};
\node at (-.54,0,{-\zz*.67-.41}) {$r_2$};
\end{tikzpicture}}
\begin{tikzpicture}[comparison]
\node[heading] at (0,2.52) {(a) Unfolded $\polyprod{5}{\{4\}}$};
\node[heading] at (4.8,2.52) {(b) $\polyprod{5}{\{4\}}$ projected along $e$};
\node[heading] at (10.25,2.52) {(c) $\twist{5}{\{3\}}$ projected along $e$};
\node[inner sep=0pt] at (0,0) {\prismdetail};
\node[anchor=base,inner sep=0pt] at (4.8,.68) {\cornerprojection{0}};
\node[anchor=base,inner sep=0pt] at (10.25,.68) {\cornerprojection{1}};
\end{tikzpicture}
\caption{The prism and two cubes at $e$ in (a) project to the pentagon
and two adjacent squares in (b). In (c) the antiprism, tetrahedron and
square pyramid at $e$ project to an irregular hexagon, a triangle and
a rhombus. In both projections the yellow loop becomes an edge in
$b^\perp$, perpendicular to the dashed bisector $b$ but oblique to
$r_1$ and $r_2$ in (c).}
\label{fig:prism-corner}
\end{figure}

\paragraph{Projection along a lateral edge.}
Now project the ring, its hull $K$, and the polytope $Q$ along $e$
onto the perpendicular slice through its midpoint $O$
(Figure~\ref{fig:prism-corner}). The resulting corners $C_K\subseteq C_Q$
agree with those in the slice, since both tangent cones contain the line
through $e$. Since $e$ itself is perpendicular to $b$, the projected
loop lies in the plane $b^\perp$ through $O$.

The same direction $b$ bisects the wedge of $F$. For a prism this is
the angle bisector at a vertex of the regular $p$-gon. For an antiprism
the half-turn about the line through $O$ parallel to $b$ exchanges the
two triangles at $e$, and $b$ points into the wedge.

The following lemma shows that when $\Sigma=\pi$, the plane $b^\perp$
containing the projected loop supports the corner $C_Q$.

\begin{lemma}[Supplementary face angles]\label{lem:half-turn}
Choose one face of a three-dimensional convex polyhedral corner.
Suppose the angles of the remaining faces sum to $\pi$. Then the plane
through the vertex perpendicular to the angle bisector of the chosen
face supports the corner. If the corner has three faces, this plane
meets it along the edge common to the other two faces. Otherwise it
meets the corner only at the vertex.
\end{lemma}
\begin{proof}
Let $r_1,r_2$ be unit vectors along the two edges of the chosen face,
pointing away from the vertex. Let $y$ be the unit direction of any
other edge. Splitting the complementary chain at $y$ and applying the
triangle inequality to each part gives
\[
 \angle(r_1,y)+\angle(y,r_2)\le\pi.
\]
Equality holds when the corner has three faces. Otherwise at least
one part contains an intervening edge. Since its angle sum is less
than $\pi$, equality would place that edge in the planar wedge spanned
by the two end rays, contradicting extremality.

Taking cosines in $\angle(r_1,y)\le\pi-\angle(y,r_2)$ gives
$(r_1+r_2)\cdot y\ge0$, with the same equality condition.
The vector $r_1+r_2$ bisects the chosen angle and has positive dot
product with both $r_1$ and $r_2$. Since the edges generate the corner,
the result follows.
\end{proof}

The next edge of the loop projects to a nontrivial segment in $b^\perp$
starting at $O$. Thus $b^\perp$ meets $C_Q$ beyond its vertex. At zero
excess, Lemma~\ref{lem:half-turn} therefore gives exactly three faces,
with the projected loop along the edge common to the two complementary faces.

\begin{lemma}[From a lateral edge to the whole ring]\label{lem:ring-comparison}
Let $F$ be a prism in an aligned ring or an antiprism in a twisted ring.
Zero excess at one lateral edge of $F$ makes the loop through it the
boundary of a regular transverse $2$-face of $Q$. If the excess vanishes
at every lateral edge of $F$, then $Q=K$ and $Q$ belongs to one of the
three families in Section~\ref{sec:families}.
\end{lemma}
\begin{proof}
At a lateral edge $e$ of zero excess, the inverse image of $b^\perp$
is a supporting hyperplane of $Q$ containing the entire loop.
The exposed face projects into the single edge $C_Q\cap b^\perp$,
so it has dimension at most two. Since it contains a closed cycle
of edges of $Q$, it is a polygon with precisely that boundary.
This transverse face $X_2$ is regular. To prove $Q=K$, we first
identify the ring hull $K$.

\emph{Aligned rings.}
Here $X_2$ is a translate of the center polygon $B$. Thus $B$ is a
regular $q$-gon and $K=\polyprod{p}{B}$ is a duoprism.

\emph{Twisted rings.}
The vertices of $X_2$ project onto just two points in $L$, so they
lie on two parallel lines in the plane of $X_2$. Each line meets the
circumcircle in at most two points. Thus $X_2$ is an equilateral triangle
or a square (Figure~\ref{fig:phase-lines}).
Projection onto $M$ preserves lengths along the phase lines and shortens
each edge between phases to $h_p$. For a triangle, $B$ has sides
$1,h_p,h_p$, giving $K=\twist{p}{\{3\}}$.
For a square, the phase lines contain opposite sides, so $B$ is a
$1\times h_p$ rectangle and $K=A_p\times\unitsegment$.

\emph{From $K$ to $Q$.}
Now suppose the excess vanishes at every lateral edge of $F$.
At each such edge $C_K$ contains all three edges of $C_Q$, two
from $F$ and the third along the projected loop. Hence $C_K=C_Q$.
At the midpoint of the edge, each tangent cone is the sum of the
projected corner and the line parallel to the edge. The tangent
cones therefore agree, so every supporting hyperplane of $K$ through
that edge supports $Q$.

Every complementary facet of $K$ contains a transverse polygon
(Section~\ref{sec:two-products} and Lemma~\ref{lem:general-twist}).
Its boundary follows one lateral edge of each ring facet, including $F$.
Thus every complementary facet supports $Q$. The ring facets already
support $Q$, so $Q$ lies in every facet halfspace of $K$, giving $Q=K$.
\end{proof}

\begin{proof}[Proof of Theorem~\ref{thm:main}]
Let $N$ be as in~\eqref{eq:cutoff} and choose a $p$-gonal $2$-face
with $p\ge N$. Since $p>10$, every facet containing this face is a
$p$-prism or $p$-antiprism~\cite[Theorem 2]{grunbaum-johnson}.
Lemma~\ref{lem:tube} gives a ring through the chosen face. By the finite-angle
gap every lateral edge has zero excess. Applying Lemma~\ref{lem:ring-comparison}
to a prism in an aligned ring or an antiprism in a twisted ring gives
$Q=K$, hence one of the three completions above.

Outside these families every polygonal face has fewer than $N$ sides.
Corollary~\ref{cor:bounded-polygons} therefore gives only finitely many
such polytopes up to congruence.
\end{proof}

\FloatBarrier

\section{Proof in higher dimensions}\label{sec:recursive-proof}
\label{sec:recursive-sketch}\label{sec:induction-obstruction}

We first prove by induction that we can factor out a polygon
parallel to any chosen face with sufficiently many sides. The
geometric argument follows the dimension-$4$ proof, with
higher-dimensional counterparts of the ring and its transverse polygon.

A \emph{polygon reduction} along a polygonal face of a CRF $d$-polytope $Q$ expresses
$Q$ as a Cartesian or twisted product with the polygon factor parallel
to that face. The other factor is a transverse $(d-2)$-face of $Q$.

The angle comparison gives a reduction along \emph{one} large face.
If its direction differs from the chosen direction, a parallel copy of
the chosen polygon remains in the transverse face. By induction we
can remove it there. One interchange then gives the desired reduction
of $Q$ (Section~\ref{sec:complete-induction}). Repeated reduction will
give the finite list of families.

\paragraph{The induction hypothesis.}
The classical classification gives the required reduction in
dimension $3$. In dimension $4$, the proof of Theorem~\ref{thm:main}
starts with the chosen face and identifies the ring hull through it.
For $d\ge5$, assume only the first assertion of
Theorem~\ref{thm:recursive-classification} in dimensions $3$ through
$d-1$. Within each facet we can therefore reduce along any sufficiently
large polygon it contains. This lets us follow the same polygon
direction from facet to facet as in dimension $4$.

\subsection{What changes in higher dimensions}\label{sec:recursive-outline}

The key to extending the dimension-$4$ proof is that the angle
comparison still takes place in a \emph{three-dimensional convex corner}.

The higher-dimensional analogue of the $p$-ring is the
\emph{$p$-structure}. We follow a $p$-gon through its parallel
copies and collect the facets containing them, together with their
faces (Section~\ref{sec:recursive-structures}). As in dimension $4$,
one orientation of the bases gives an aligned structure and two
orientations give a twisted structure.
Projection perpendicular to the $p$-gonal bases takes the $p$-structure
onto the boundary of a $(d-2)$-dimensional center polytope $C_p$,
generalizing the center polygon of dimension $4$.

A \emph{ridge} has codimension two and a \emph{peak} has codimension
three. In a facet of the $p$-structure, each transverse
$(d-3)$-face is a \emph{comparison peak}. It plays the role of a
lateral edge in dimension $4$.

Slicing perpendicular to a $(d-3)$-face leaves exactly three dimensions.
Thus the bounds on the complementary angle sum in
\eqref{eq:chain-distance} apply unchanged. Once the sum is $\pi$,
the same lemma on supplementary face angles (Lemma~\ref{lem:half-turn})
gives the supporting plane we use to recover a transverse face of
the whole polytope, one dimension higher than the peak
(Table~\ref{tab:ring-to-structure}).

\begin{table}[H]
\centering\small
\renewcommand{\arraystretch}{1.15}
\begin{tabular}{@{}llll@{}}
\toprule
 & Dimension $4$ & Dimension $5$ & Dimension $d$\\
\midrule
Center & Polygon $B$ & Polyhedron $C_p$ & $(d-2)$-polytope $C_p$\\
Comparison peak & Lateral edge $e$ & Polygon $H$ & $(d-3)$-face $H$\\
Perpendicular slice & $3$-dimensional corner & $3$-dimensional corner & $3$-dimensional corner\\
Transverse face & Polygon $X_2$ & Polyhedron $X_3$ & $(d-2)$-face $X_{d-2}$\\
\bottomrule
\end{tabular}
\caption{The angle comparison and the transverse face it recovers.}
\label{tab:ring-to-structure}
\end{table}

The main difficulty in extending Step~\ref{step:ring-finite} of
Section~\ref{sec:four-d-outline} is that the comparison peak may itself
contain large polygons. In dimension $6$, for example, consider
$\polyprod{p}{\polyprod{q}{\{r\}}}$ with $p$, $q$, and $r$ all large.
Every facet through a $p$-gonal base
retains either the $q$-gon or the $r$-gon, and so does its comparison peak.

\paragraph{Which polygon do we remove first?}
As in dimension $4$, we must choose a facet for the angle comparison.
In an aligned structure we may use any facet. In a twisted structure
we must choose a facet containing both phases. We call the facets
we can use \emph{eligible}.

Section~\ref{sec:forcing-excess} uses the pigeonhole principle to
separate the polygon sizes into small and large ranges.
Among all large polygon directions and their eligible facets, choose
a pair for which the facet contains as few other large polygon directions
as possible. Count distinct directions separately even when the polygons
have the same number of sides, and break ties arbitrarily. We first
reduce along the direction selected by this rule.

This choice rules out one difficulty. A complementary facet might
introduce no new large direction but be twisted along a large direction
already in the peak. Removing a Cartesian factor preserves the angle
at the peak. For a twisted product we have no such guarantee.

The peak contains all the large directions of the chosen facet except
the one we are removing. Such a complementary facet would therefore
have one fewer large direction and would itself be eligible in the
direction of its twisted product, contradicting our choice.

If no new large direction occurs, removing the Cartesian factors lets
us apply the finite-angle gap. Otherwise two wedges fill the chain.
Perpendicular polygon planes make their angles supplementary.

Thus the excess again vanishes. One peak recovers the transverse
face, and all comparison peaks of the chosen facet together show
that the hull of the bases is $Q$.

\subsection{Build the structure from known facets}
\label{sec:recursive-structures}\label{sec:five-d-tube}

Choose an integer $T$ above the lower-dimensional thresholds, including
the cutoff $10$ for polyhedra. By induction, we can reduce along any
polygon with at least $T$ sides in every proper face of $Q$ of
dimension at least $3$ containing it. A larger cutoff will be needed
to obtain a reduction of $Q$ itself (Section~\ref{sec:forcing-excess}).

As in dimension $4$, we follow a polygon through its parallel copies.
Start with a $p$-gon of $Q$ with $p\ge T$ and direction plane $L_p$.
The subscript records the size of the chosen polygon. Polygons in
distinct directions may have the same size.
By Theorem~\ref{thm:recursive-classification} in dimension $d-1$,
each facet containing it is $\polyprod{p}{Y}$ or $\twist{p}{Y}$ for a
CRF $(d-3)$-polytope $Y$, with bases parallel to $L_p$.
Cross each ridge containing such a base and continue through
the adjacent facets. Every encountered facet has the same two forms.
The common base fixes the direction plane and, after projection onto
that plane, the circumcircle and the two possible phases. These data
therefore agree throughout the continuation.

These facets and their faces form the \emph{$p$-structure}. It is
\emph{aligned} if all bases have one orientation and \emph{twisted}
otherwise. The remaining facets and their faces form its \emph{complement}.
Write $M_p=L_p^\perp$. The \emph{center polytope} $C_p=\pi_{M_p}(Q)$
is the orthogonal projection of $Q$ onto $M_p$.

Each structure facet has normal in $M_p$ and projects to a facet of
$C_p$ of dimension $d-3$. Distinct facets have distinct projections
because a supporting normal exposes a single face of $Q$.

Let $S$ be a ridge of $C_p$ in a projected facet $G$. A normal
exposing $S$ lifts to a normal exposing its full preimage $R$ in $Q$.
The known facet over $G$ supplies a whole $p$-gon over each vertex
of $S$. Thus $R$ projects onto $S$ and its direction space contains
the entire kernel $L_p$, so $\dim R=\dim S+2=d-2$.
The other facet of $Q$ through $R$ contains a base, so it too has
normal in $M_p$. It therefore projects to the other facet of $C_p$
through $S$.
The projected collection is closed under facet adjacency. Since that
adjacency graph is connected, it covers all of $\partial C_p$.

The \emph{fiber} over a point of $C_p$ consists of all points of $Q$
projecting to it. A normal exposing a center facet exposes the
corresponding facet of the $p$-structure in $Q$. This determines
the entire fiber at each boundary point. In particular, the fiber
over a center vertex is its designated $p$-gon. Let $K_p$ be the
convex hull of the designated bases. It contains all structure facets,
lies in $Q$ and projects onto $C_p$.

Call a center facet $G$ and the structure facet over it \emph{mixed}
if both phases occur there. The structure facet is then $\twist{p}{Y}$,
and $G$ is the level compression of $Y$. The phase labels $0,1$
therefore extend affinely over $G$. Otherwise the structure facet
is $\polyprod{p}{Y}$ and $G$ is congruent to $Y$. Every twisted structure has
a mixed facet, since constant phases on adjacent facets must agree.

\begin{lemma}[Supporting directions]\label{lem:structure-support}
Every nonzero $n\in M_p$ exposes a face of $Q$ containing a
designated $p$-gon. Every polygonal face parallel to $L_p$ is one of
these bases, and every facet containing one belongs to the $p$-structure.
\end{lemma}
\begin{proof}
Over each vertex of the exposed face of $C_p$, the entire designated
base maximizes the functional. A normal exposing a polygon parallel
to $L_p$ lies in $M_p$, so that polygon must itself be a designated
base. A facet containing such a base also has normal in $M_p$ and
projects to a center facet, whose preimage belongs to the structure.
\end{proof}

\begin{lemma}[Perpendicular polygon planes]
\label{lem:recursive-perpendicular}\label{lem:five-d-perpendicular}
Distinct direction planes of polygons with at least $T$ sides are perpendicular.
There are at most $\lfloor d/2\rfloor$ such directions, with one
polygon parameter per direction.
\end{lemma}
\begin{proof}
For two such planes $L_p,L_q$ we have
$\dim(L_p^\perp\cap L_q^\perp)\ge d-4\ge1$.
A nonzero normal in this intersection exposes a proper face containing
a designated polygon from each structure, by
Lemma~\ref{lem:structure-support}.
A $3$-face with a sufficiently large polygon is a prism or antiprism,
so cannot contain two distinct large directions.
In higher-dimensional proper faces, reduce along $L_p$ by
Theorem~\ref{thm:recursive-classification} in that dimension. The other large polygon
comes from the transverse
polytope, by Corollary~\ref{cor:construction-polygons}.
In a Cartesian product its plane is perpendicular to $L_p$.
In a twisted product the marking is constant on that polygon, so
compression preserves its plane. Thus $L_p\perp L_q$ in either case.
The dimension bound follows. By Lemma~\ref{lem:structure-support},
all bases parallel to $L_p$ belong to one structure and have $p$ sides.
\end{proof}

\subsection{Comparing angles at a peak}\label{sec:comparison-peaks}
The phases of the bases in a structure facet determine its comparison
peaks.

Let $G$ be a facet of $C_p$ and $F$ the facet of $Q$ projecting onto
$G$. If $G$ has constant phase, then $F=\polyprod{p}{G}$.
Take the peak $H=\{a\}\times G$ at a vertex $a$ of the polygon.

If $G$ is mixed, take two consecutive vertices around the common
circle of the phase polygons, one from each phase. Over each vertex
of $G$ choose the polygon vertex of its phase from this pair. Their
hull is the peak $H$, a copy of the transverse polytope $Y$ before
compression (Lemma~\ref{lem:general-twist}). Write $\delta_p$ for the
length of the chord joining the pair. A unit lateral edge of
$A_p$ projects onto the chord and rises by $h_p$ perpendicular to the
base plane, so Pythagoras and \eqref{eq:heights} give
\[
 \delta_p^2=1-h_p^2=\frac{1}{2(1+c_p)}.
\]
There are $p$ comparison peaks over a constant-phase facet and $2p$
over a mixed facet, one for each choice of vertex or consecutive pair.
Each projects bijectively onto $G$, so $F$ is the only facet of the
$p$-structure containing it.

In the slice perpendicular to $H$ at a relative interior point,
write $\alpha_F$ for the angle of the wedge of $F$, $\Sigma_H$ for
the sum of the complementary angles and $E_H=\Sigma_H-\pi$ for the
signed excess. Exactly as in Section~\ref{sec:ring-comparison}, the
triangle inequality for angles and positive angular defect~\cite{shephard1968}
give
\begin{equation}\label{eq:peak-defect}
 \alpha_F<\Sigma_H<2\pi-\alpha_F,\qquad
 |E_H|<\pi-\alpha_F.
\end{equation}
For constant phase the wedge is the angle of the regular $p$-gon at
$a$, so $\pi-\alpha_F=2\pi/p$. For mixed phase, projecting along the
directions parallel to the levels reduces the calculation to the
lateral edge of an antiprism (Appendix~\ref{sec:five-d-excess}).
In either case the bisector points toward the polygon center in $L_p$,
from the chosen vertex or the midpoint of the chosen chord.

If $\Sigma_H=\pi$, Lemma~\ref{lem:half-turn} shows that the plane
$\Pi$ through the corner vertex perpendicular to this bisector supports
the corner. As in Lemma~\ref{lem:ring-comparison}, we choose $G$ mixed
if the structure is twisted. Zero excess at one peak over $G$ then
exposes a transverse $(d-2)$-face, and zero excess at all such peaks
gives $Q=K_p$ (Proposition~\ref{prop:zero-excess-completion}).

\paragraph{A uniform angle bound.}
For a fixed marked transverse face, $\alpha_F$ approaches $\pi$ as
$p$ grows. But the transverse face may itself vary with $p$.
In a twisted product, let $h$ and $h'$ be the level distances before and after
compression. We must rule out the possibility that $h'$ approaches
zero as other polygon sizes grow. By~\eqref{eq:structure-gamma},
\[
 \tan\!\left(\frac{\pi-\alpha_F}{2}\right)
 =\frac{h}{h'}\tan\!\left(\frac{\pi}{2p}\right),
 \qquad \left(\frac{h}{h'}\right)^2=1+\frac{\delta_p^2}{(h')^2}.
\]
A positive lower bound on $h'$ will therefore give a uniform angle bound.
With the core, products and markings fixed, increasing any polygon size
cannot decrease $h'$. We can therefore obtain a lower bound by
considering finitely many minimal choices of the parameters.

\begin{lemma}[Compressed level distances]\label{lem:compressed-height}
In all twisted structure facets with $p\ge T$, the compressed level
distance has a positive lower bound depending only on $d$.
\end{lemma}
\begin{proof}
By induction, reduce the marked transverse $(d-3)$-polytope $Y$
along polygons with at least $T$ sides until none remain. Since
$T>10$, the marking descends at each step by
Lemma~\ref{lem:marking-descent}. A marked polygon has at most four
sides, so no further reduction is needed in dimension two.
Corollary~\ref{cor:bounded-polygons} leaves finitely many possible
cores, including also the unit segment.

Each step lowers the dimension by two. All product markings descend
to the core, which has finitely many markings. Fix one of the finitely
many choices of core, products and markings. Let $\mathbf q$ be the
polygon sizes and $a$ the gradient of the marking on the core
induced by the given marking of $Y$.
The marking is constant in the directions of the
polygon factors. Thus $h^2$ is the least squared length, in the core metric
$G(\mathbf q)$ of~\eqref{eq:template-metric}, of a displacement that
changes the marking by one. Compression gives
\[
 (h')^2=h^2-\delta_p^2
 =\min_{a\cdot v=1}v^{\mathsf T}G(\mathbf q)v-\delta_p^2.
\]
Increasing any entry of $\mathbf q$ decreases or leaves unchanged
its compression term. Increasing $p$ decreases $\delta_p^2$. Hence
$(h')^2$ is nondecreasing in each coordinate of $(\mathbf q,p)$. By Dickson's lemma~\cite{dickson},
the admissible integer tuples $(\mathbf q,p)$ have finitely many
coordinatewise minimal elements, and each tuple dominates one of them.
The least compressed distance at these minimal tuples, over all choices
of core, products and markings, is positive.
\end{proof}

Consequently $\pi-\alpha_F=O(1/p)$ uniformly in all other polygon
sizes for both constructions.

\subsection{Other large polygons at a peak}\label{sec:other-large-peaks}
We now estimate the angle contributed by a complementary facet
that introduces a large polygon direction absent from the peak.
The two ridges through the peak in that facet play the roles of
the two faces at an edge in Lemma~\ref{lem:large-ring-edge}.

\begin{lemma}[Angles at a peak in a second structure]\label{lem:peak-roles}
Let $U=\polyprod{t}{Y}$ or $\twist{t}{Y}$ be a facet of $Q$ with $t\ge T$, and let $H$ be a peak
in $U$ containing no polygon parallel to $L_t$. Of the two ridges
of $Q$ in $U$ through $H$, at most one contains a $t$-gonal base.
As $t$ grows, the angle of $U$ at $H$ tends uniformly to $\pi$ if
neither ridge contains a base, and to $\pi/2$ if one does.
\end{lemma}
\begin{proof}
A ridge containing a base has outward normal within $U$ perpendicular
to $L_t$. If both ridges contained bases, the sum of their outward
normals would expose $H$ in $U$ and would be constant on each base.
Then $H$ would contain a whole base.

Choose a vertex $v$ of $H$ and let $e_v$ be the outward unit radius
to $v$ in its base. For each ridge $R$ through $H$ that contains no
base, choose a transverse copy of $Y$ in $R$ through $v$
(Section~\ref{sec:two-products} and Lemma~\ref{lem:general-twist}).
At this comparison peak the two outward normals in $U$ make angle
$\pi-\alpha_U$. Their bisector points along the outward radius through
the selected vertex or chord midpoint. Thus the outward unit normal
$\nu_R$ of $R$ in $U$ satisfies
\[
 \angle(\nu_R,e_v)\le \frac{\pi-\alpha_U}{2}+\frac{\pi}{2t}.
\]
The bound tends uniformly to zero by Section~\ref{sec:comparison-peaks}.
Both ridges use the same $e_v$, and a ridge containing a base has
normal perpendicular to $e_v$. Taking the supplement of the angle
between the normals gives the two limits.
\end{proof}

When two wedges fill the complementary chain, we can use the bisector
from Lemma~\ref{lem:half-turn} in reverse. A common ray perpendicular
to the bisector makes the two angles supplementary.

\begin{lemma}[Two complementary wedges]\label{lem:two-wedges}
Let $H$ be a comparison peak of a $p$-structure facet $F$.
Suppose exactly two complementary facets meet there and their common
ridge $J$ contains a $t$-gon in a direction absent from $H$.
If $p,t\ge T$, then $\Sigma_H=\pi$.
\end{lemma}
\begin{proof}
By induction $J$ is a Cartesian or twisted product in direction $L_t$.
Its facet $H$ cannot be parallel to the whole plane $L_t$,
since a normal in $J$ perpendicular to $L_t$ would expose a face
containing a $t$-gonal base. Thus projection along $H$ takes $L_t$
onto the line of the ray common to the two complementary wedges.

Let $y$ be the unit vector along this ray and $r_1,r_2$ the unit
rays of the wedge of $F$, as in Lemma~\ref{lem:half-turn}.
Only $F$ among the facets through $H$ contains a $p$-gonal base,
so $L_t$ differs from $L_p$. By Lemma~\ref{lem:recursive-perpendicular},
$L_t\perp L_p$. The bisector $r_1+r_2$ lies in $L_p$ and is perpendicular
to $H$, so it remains perpendicular to the projected line. Hence
\[
 (r_1+r_2)\cdot y=0,\qquad
 \angle(r_1,y)+\angle(y,r_2)=\pi.
\]
\end{proof}

\subsection{Forcing zero excess and completing the structure}
\label{sec:forcing-excess}

The threshold $T$ allows us to reduce polygons within the facets of $Q$.
We now seek a larger threshold $M$ that guarantees a reduction of $Q$ itself.
For each proposed bound $B$ on the sizes of the small polygons,
the resulting finite-angle gap tells us how many sides the large
polygons must have. We use the pigeonhole principle to choose $B$
so that no polygon size falls between the two bounds.

For an integer $B\ge T$, let $\mathcal W(B)$ consist of the intrinsic
dihedral angles of unit-edge CRF polytopes of dimensions $2$ through
$d-1$ whose polygon sizes are below $B$. Include the interior angles
of polygons in dimension $2$. This set is finite by
Corollary~\ref{cor:bounded-polygons}. Let $\varepsilon=\varepsilon(B)$
be the gap in~\eqref{eq:epsilon}. In particular,
$0<\varepsilon\le\min\mathcal W(B)\le\pi/3$.

Choose an integer $N(B)>B$ so that for polygons with at least $N(B)$ sides
the comparison angle in Section~\ref{sec:comparison-peaks} differs from
$\pi$ by less than $\varepsilon/4$, and the angles in
Lemma~\ref{lem:peak-roles} differ from their respective limits by
less than $\varepsilon/4$. These uniform bounds depend only on $d$ and $B$.

\begin{lemma}[Separation of polygon sizes]\label{lem:separation}
There is a cutoff $M$ depending only on $d$ such that if $Q$ has
a polygon with at least $M$ sides, we can choose $B\ge T$ so that
every polygon size is either below $B$ or at least $N(B)$, and
at least one size lies in the latter range.
\end{lemma}
\begin{proof}
Starting at $T$, use each upper bound as the next lower bound.
Put
\[
 k=\lfloor d/2\rfloor,\qquad B_0=T,\qquad
 B_{i+1}=N(B_i)\quad(0\le i<k),\qquad M=B_k.
\]
By Lemma~\ref{lem:recursive-perpendicular}, polygons with at least
$T$ sides occur in at most $k$ directions, with one polygon size per
direction. One of these sizes is at least $M$, leaving at most $k-1$
sizes to occupy the $k$ disjoint intervals $[B_i,B_{i+1})$.
By the pigeonhole principle one interval is empty. Its left endpoint
gives the required $B$, since $N(B)\le M$.
\end{proof}

\begin{proposition}[Inductive step]\label{thm:recursive-extraction-step}
Assume the first assertion of Theorem~\ref{thm:recursive-classification}
in dimensions $3$ through $d-1$. If $Q$ has a polygon with at least $M$ sides,
then $Q$ admits a reduction along a polygon with at least $T$ sides.
\end{proposition}
\begin{proof}
Take $B$ from Lemma~\ref{lem:separation}. Call polygons with at
least $N(B)$ sides \emph{large}. There is at least one, and $N(B)>T$.
For each large direction $L_p$, every facet of its structure is
eligible in the aligned case and only mixed facets are eligible in
the twisted case. Choose a pair $(L_p,F)$ minimizing the number of
other large directions in $F$, as in Section~\ref{sec:recursive-outline}.

Each comparison peak $H$ of $F$ is a copy of its transverse polytope.
Thus its large directions are those of $F$ except $L_p$
(Corollary~\ref{cor:construction-polygons}). Since $p\ge N(B)$,
\eqref{eq:peak-defect} gives $|\Sigma_H-\pi|<\varepsilon/4$.
Consider a complementary facet $U$ at $H$.

\emph{No new large direction.}
Suppose every large direction in $U$ occurs in $H$. Since $H\subset U$,
the two have exactly the same large directions, one fewer than $F$.
By Lemma~\ref{lem:structure-support}, $U$ is a structure facet in
each such direction. If $U$ were mixed in direction $L_q$, we could
have chosen $(L_q,U)$ instead of $(L_p,F)$, contradicting minimality.
Thus $U$ is a Cartesian product in every such direction.

If $U$ contains no large polygon, its angle at $H$ already belongs
to $\mathcal W(B)$. Otherwise, for one such direction write
$U=\polyprod{q}{Y}$. The $q$-gon in $H$ makes any functional
exposing $H$ constant along $L_q$. Hence $H=\polyprod{q}{Z}$
for a face $Z$ of $Y$. The angle of $U$ at $H$ is exactly the angle
of $Y$ at $Z$, since the perpendicular slice is unchanged.
To remove the $q$-factor, expose a vertex of it by a functional in
$L_q$. This selects copies of $Y$ and $Z$ in $U$ and $H$.
The functional is constant along every other large polygon plane
by Lemma~\ref{lem:recursive-perpendicular}, so each of those factors
remains intact. Removing them all leaves a CRF face with polygon
sizes below $B$. Thus the angle belongs to $\mathcal W(B)$.

\emph{A direction absent from the peak.}
Now suppose some complementary facet $U$ contains a large $t$-gon
in a direction absent from $H$. By Lemma~\ref{lem:peak-roles}, each
facet introducing a new large direction contributes an angle within
$\varepsilon/4$ of $\pi$ or $\pi/2$. All remaining angles belong to
$\mathcal W(B)$. Since $\varepsilon\le\pi/3$, every complementary
angle is therefore at least $\varepsilon$.

There are at least two complementary wedges. An angle within
$\varepsilon/4$ of $\pi$ would leave less than $\varepsilon/2$ for
all the others. Hence one of the ridges of $U$ through
$H$ contains a $t$-gonal base. Since $U$ is a complementary facet,
$L_t\ne L_p$ by Lemma~\ref{lem:structure-support}. Every large direction
of $F$ except $L_p$ occurs in $H$, so $L_t$ cannot occur in $F$.
The facet across this ridge is therefore a second complementary facet,
also contributing an angle within $\varepsilon/4$ of $\pi/2$.
A third would give $\Sigma_H>\pi-\varepsilon/2+\varepsilon$,
again exceeding the bound. The two wedges therefore fill the chain,
and Lemma~\ref{lem:two-wedges} gives $\Sigma_H=\pi$.

\emph{Completion.}
If no complementary facet introduces a new large direction, every
angle belongs to $\mathcal W(B)$ and the finite-angle gap
(Lemma~\ref{lem:finite-angle-gap}) gives the same equality.
Thus the excess vanishes at every comparison peak of $F$.
Proposition~\ref{prop:zero-excess-completion} gives $Q=K_p$ and a
reduction along $L_p$, with $p\ge N(B)>T$.
\end{proof}

\subsection{Completing the induction}\label{sec:complete-induction}

The inductive step requires at most one interchange. We then deduce
finiteness by repeated reduction.

\begin{proof}[Proof of Theorem~\ref{thm:recursive-classification}]
Let $Q$ be a CRF $d$-polytope with $d\ge5$ and choose a $p$-gonal
face of $Q$ with $p\ge M$.
Proposition~\ref{thm:recursive-extraction-step} gives a reduction
along a $q$-gon with $q\ge T$. If the two direction planes coincide,
this is the required reduction. Otherwise, by
Corollary~\ref{cor:construction-polygons}, the transverse
$(d-2)$-face contains a parallel copy of the chosen $p$-gon.
Since $p\ge M>T$, the induction hypothesis gives a reduction along
that copy. Write $Y$ for the remaining $(d-4)$-face.

If restoring the $q$-gon requires a marking, it descends to $Y$
by Lemma~\ref{lem:marking-descent} since $p\ge M>T>10$.
Any marking for the $p$-gon is already on $Y$.
Proposition~\ref{prop:interchange} therefore lets us interchange
the products. When both are twisted, we obtain
\[
 Q=\twist*[\mathfrak m_2]{q}{\twist[\mathfrak m_1]{p}{Y}}
  =\twist*[\mathfrak m_1]{p}{\twist[\mathfrak m_2]{q}{Y}}.
\]
The interchange also applies to Cartesian products and preserves
both polygon directions. Thus the $p$-gon adjoined last is parallel
to the chosen face. Restoring just the $q$-gon gives the required
transverse face (Section~\ref{sec:two-products} and
Lemma~\ref{lem:general-twist}). This completes the induction.

\emph{The finite list of families.}
Fix a common cutoff above ten for the first assertion in dimensions
$3$ through $d$. Repeatedly reduce along any polygon above the cutoff.
If the remainder is itself a polygon above the cutoff, take a point
as its core. Corollary~\ref{cor:bounded-polygons} leaves only finitely
many cores, allowing also a point or the unit segment, and finitely
many exceptions requiring no reduction.

Reconstruction takes at most $\lfloor d/2\rfloor$ products.
All markings descend to the core by Lemma~\ref{lem:marking-descent}.
Each core has finitely many vertex partitions, so only finitely many
choices remain apart from the polygon sizes.

Each construction with at least one factor gives an infinite family.
Hold the preceding polytope fixed and increase the size $p$ of the
last polygon. Cartesian products are always admissible, and twisted
products remain admissible since $\delta_p$ decreases with $p$
(Appendix~\ref{sec:twist-construction}). The vertex count grows
without bound.
\end{proof}

\section{Applications of the recursive classification}\label{sec:applications}

Theorem~\ref{thm:recursive-classification} reduces the problem of listing
the infinite families in dimension $d$ to studying the transverse
polytopes in dimension $d-2$ and their two-level markings. In
dimension $5$ the classical list of polyhedra lets us carry out
the count. Dimension $6$ illustrates what remains to be done.

\subsection{The explicit dimension-5 classification}\label{sec:five-d-identify}

In dimension $5$ the transverse face is a polyhedron. To count the
twisted families we need its possible two-level markings.
Appendix~\ref{sec:two-level-proof} proves the following proposition.

\begin{proposition}[Two-level markings]\label{prop:two-level-markings}
Up to congruence and interchange of levels, the two-level markings of
unit-edge CRF polyhedra are exactly those in
Figure~\ref{fig:two-level-inputs}. Every such polyhedron is inscribed,
and the admissible values of $p$ are exactly those given in
Section~\ref{sec:five-d-twists}.
\end{proposition}

\begin{proof}[Proof of Theorem~\ref{thm:five-d-classification}]
Theorem~\ref{thm:recursive-classification} in dimension $5$ gives the reduction
along any sufficiently large $p$-gon.
If a second large direction occurs, the recovered transverse polyhedron
$X_3$ contains a $q$-gon in that direction by
Corollary~\ref{cor:construction-polygons}. For $q>10$ the classical
classification gives $X_3=P_q$ or $A_q$, and the only markings are the
base markings in Figure~\ref{fig:two-level-inputs}(j)--(k). Thus the
four possibilities are
\[
 \polyprod{p}{P_q},\qquad \polyprod{p}{A_q},\qquad
 \twist{p}{P_q}=\polyprod{q}{A_p},\qquad \twist{p}{A_q}.
\]
Together with Lemma~\ref{lem:recursive-perpendicular}, this proves the claim
about two large directions in Theorem~\ref{thm:five-d-classification}.
For $p,q>10$ the number of twisted directions distinguishes the three
families.

The classical polyhedron classification and Proposition~\ref{prop:two-level-markings}
give $108+8+1=117$ one-parameter families. For $p>10$, the only
polygonal faces with more than ten sides in these families are the
fiber $p$-gons, by Corollary~\ref{cor:construction-polygons}.
Their centers and orientations determine the center polyhedron and
the phases up to interchange. Undoing any compression as in
Appendix~\ref{sec:twist-construction} therefore recovers the transverse
polyhedron and its marking, if any, up to congruence. Thus the $117$
families are distinct. In a two-parameter family with one polygon size
$p>10$ and the other $q\le10$, the same recovery gives $P_q$ or $A_q$,
unmarked or marked by its bases. None of the $117$ inputs has this
form. In particular, the $2+4$ marking of $P_3$ differs from its
$3+3$ base marking.

This gives $117+3=120$ families in all. Outside these families
polygon sizes are bounded, so Corollary~\ref{cor:bounded-polygons}
gives finitely many exceptions.
\end{proof}

\subsection{Beyond dimension 5}\label{sec:beyond-five}

In dimension $6$ the transverse faces are $4$-polytopes. Each
exceptional $4$-polytope $X_4$ gives a family $\polyprod{p}{X_4}$.
Each two-level marking of $X_4$ with level distance greater than
$1/2$ also gives a twisted family.
Theorem~\ref{thm:recursive-classification} guarantees a finite list of
infinite families in dimension $6$. However, to enumerate them we
would need a classification of the exceptional $4$-polytopes.

In dimensions $4$ and $5$, the two-level condition guarantees that
the transverse polytope of a twisted product is inscribed in a sphere
(Section~\ref{sec:five-d-twists}). This ceases to hold in dimension $6$,
distinguishing our marked polytopes from Klitzing's segmentotopes.
Joining two regular $4$-simplices along a common tetrahedron gives
a polytope with no circumsphere, the tetrahedral
bipyramid $B_4$. Choose two opposite edges of the tetrahedron and
pair each with a different apex. The resulting marking $\mathfrak m$
has level distance $\sqrt{5/12}$. Since
$\delta_p\le\delta_3=1/\sqrt{3}<\sqrt{5/12}$ for every $p\ge3$,
Lemma~\ref{lem:general-twist} gives the family
\[
 \twist[\mathfrak m]{p}{B_4},\qquad p\ge3.
\]
Thus, beginning in dimension $6$, the recursive classification includes
infinite families arising from transverse polytopes that are not
inscribed in a sphere.

\FloatBarrier

\section{Conclusion}\label{sec:conclusion}

Gr\"unbaum and Johnson~\cite{grunbaum-johnson} showed that a sufficiently
large polygonal face forces a convex regular-faced polyhedron to be a
prism or an antiprism. We have shown that the same principle holds in
every dimension, with the Cartesian and twisted polygon products taking
the place of prisms and antiprisms.

It is perhaps striking that the central geometric argument remains
three-dimensional. The two elementary inequalities for face angles at
a vertex with which Gr\"unbaum and Johnson began their paper give the
angle bounds used here in every dimension. Their third observation,
that the angular defects sum to $4\pi$, has its higher-dimensional
counterpart in the finiteness argument of Appendix~\ref{sec:finiteness}.

Proposition~\ref{prop:cutoff-growth} shows that the cutoff
$N_d$ grows at least as fast as $\sqrt d$. We do not know whether
there is a constant $C$ such that $N_d\le C\sqrt d$ for all $d\ge4$.
The exact value of $N_5$ and the classification of the remaining
exceptional polytopes are open problems.

\appendix
\section{Twisted polygon products and their facets}\label{sec:twist-construction}
This appendix establishes the admissibility criterion for twisted
polygon products and proves that every admissible twisted product
is a CRF polytope.

The height $h(X_n)$ of a two-level marking is the distance between
the two parallel supporting hyperplanes containing the vertices of $X_n$.
We leave the marking implicit in the notation.
Viewed in the polygon plane, an upper vertex lies halfway
along the circular arc between two consecutive lower vertices. The
chord from either lower vertex to the upper vertex has length $\delta_p$
as in Section~\ref{sec:comparison-peaks}. A joining edge gains this component in the
polygon plane and keeps its component parallel to the marked levels.
To preserve its unit length, the level distance must decrease to $h_C$,
where Pythagoras gives
\[
 \vcenter{\hbox{\begin{tikzpicture}[font=\footnotesize]
   \coordinate (leftbase) at (135:1.95);
   \coordinate (upper) at (90:1.95);
   \coordinate (rightbase) at (45:1.95);
   \draw[black!45,densely dashed] (144:1.95) arc (144:36:1.95);
   \draw (leftbase) -- node[below] {$1$} (rightbase);
   \draw[semithick] (leftbase) -- node[above left,inner sep=1.5pt] {$\delta_p$} (upper);
   \foreach \v in {leftbase,rightbase}{
     \fill (\v) circle (1.45pt) node[below] {lower};}
   \filldraw[fill=white] (upper) circle (1.6pt) node[above] {upper};
 \end{tikzpicture}}}
 \qquad h_C^2+\delta_p^2=h(X_n)^2.
\]
The marking is admissible for $p$ exactly when $h(X_n)>\delta_p$.
Since $\delta_p^2=1-h_p^2$, \eqref{eq:heights} gives $\delta_p\searrow1/2$ as $p$ increases,
so a fixed marking admits arbitrarily large $p$ exactly when $h(X_n)>1/2$.

Gevaert formed a product of segmentotopes by taking Cartesian products
of corresponding levels. He gave the analogous height formula and
outlined an inductive description of the facets~\cite{student91}.
Gevaert also noted that the product reduces to a Cartesian product
when one input is a prism marked by its bases~\cite[post~19623]{student91}.
Klitzing recorded this identity and observed that the product is
commutative~\cite{klitzing-products}.

We call the $p$-gons placed at the vertices of the compressed polytope
the \emph{fiber polygons}.
We can determine the $2$-faces directly by asking which vertices of
each $p$-gon a supporting functional selects.

\begin{lemma}[Twisted product]\label{lem:general-twist}
For a unit-edge CRF $n$-polytope $X_n$ with a two-level marking
of distance $h(X_n)>\delta_p$, the construction $\twist{p}{X_n}$ is a unit-edge
CRF $(n+2)$-polytope. Selecting consecutive polygon vertices
of opposite phases over the two levels gives a face congruent to $X_n$.
Exactly $2p$ facets contain no fiber $p$-gon. In each of these facets,
two such transverse copies of $X_n$ together contain all its vertices.
\end{lemma}
\begin{proof}
Let $C$ be the compressed copy of $X_n$. Compression is an invertible
affine map. It preserves distances within each level and subtracts
$\delta_p^2$ from squared distances between vertices on opposite levels.
The product projects onto $C$ with a whole $p$-gon over each vertex,
so it has dimension $n+2$.

\emph{Which fibers meet a face?}
Write $(z,y)$ for the polygon and center coordinates. Consider the
face exposed by $u\cdot z+v\cdot y$. Let $s_0,s_1$ be the maximum
values of $u\cdot z$ on the two phase polygons, and let $\lambda$
be the affine function on $C$ taking the values $0$ and $1$ on the
two levels. The maximum over the fiber at each vertex $y$ of $C$ is
\[
 v\cdot y+s_0+(s_1-s_0)\lambda(y).
\]
Since this is affine in $y$, the maximizing center vertices span a
face $D$ of $C$, possibly all of $C$. Write $k=\dim D$ and let $Y$
be the corresponding face of $X_n$.

Taking $u=0$ exposes the full fibers over any face $D$ of $C$.
Their hull has dimension $k+2$ and is $\polyprod{p}{Y}$
when $Y$ lies in one level and $\twist{p}{Y}$ when it meets both.
In the latter case the level planes in $\aff Y$ are restrictions
of the two supporting hyperplanes, so $h(Y)\ge h(X_n)>\delta_p$.
Compressing $Y$ within $\aff Y$ to level distance
$\sqrt{h(Y)^2-\delta_p^2}$ gives exactly the vertex distances in $D$.

\emph{Transverse copies.}
Suppose $u\ne0$. The two phases alternate around a regular $2p$-gon.
In each phase $u$ selects the vertex nearest its direction. If two
vertices tie, they are adjacent in that phase and the other phase has
a unique maximizer halfway along the intervening arc. Thus choosing
one maximizing vertex per phase always gives a consecutive pair.

Use the same choice throughout each level. The two selected polygon
positions interpolate affinely in $\lambda$, so the convex hull of
the chosen vertices is an affine graph over $D$. This graph is congruent to $Y$, since the
chord of length $\delta_p$ restores exactly the squared distance lost
between levels in compression.
Conversely, the outward normal to any such chord, with $v=0$, exposes
the corresponding transverse copy of $X_n$ over all of $C$.

If each fiber over a vertex of $D$ contributes just one vertex,
the exposed face is this graph and has dimension $k$. Otherwise
it has dimension $k+1$, since the selected edges are parallel and
add one direction independent of the graph.

\emph{Edges and polygonal faces.}
Every edge is a fiber edge or a copy of an edge of $X_n$, hence has
unit length. The $2$-faces for $u=0$ are the fiber polygons. For
$u\ne0$, a $2$-face is a copy of a polygonal face of $X_n$ or arises
over an edge $Y$ with a tie in one phase. If both endpoints of $Y$
are in that phase, the selected unit edges are translates by a
perpendicular unit vector, so their hull is a square. If the endpoints
are on opposite levels, one fiber contributes an edge and the other
a vertex. Either endpoint of the selected edge forms a copy of $Y$
with that vertex, giving an equilateral triangle. Thus every $2$-face
is regular.

\emph{Facets without a fiber polygon.}
Such a facet has $u\ne0$. Dimension $n+1$ requires $D=C$ and a tie.
Thus $u$ points along one of the $2p$ outward edge normals of the
two phase polygons. For each such $u$, all centers maximize exactly
when $v\cdot y+(s_1-s_0)\lambda(y)$ is constant on $C$. This determines
$v$ uniquely in the center space, giving one facet per edge normal.
Each choice of endpoint in the tied phase gives a transverse copy
of $X_n$ in the facet. Together they contain all its vertices.
\end{proof}

For the marked triangle in Figure~\ref{fig:phase-lines}, selecting an
edge over the single-vertex level gives a tetrahedron. Selecting edges
over the other level gives a square pyramid. These facets meet along
a transverse triangle. For the marked square, either choice gives a
triangular prism, so two triangular prisms meet along a transverse square.

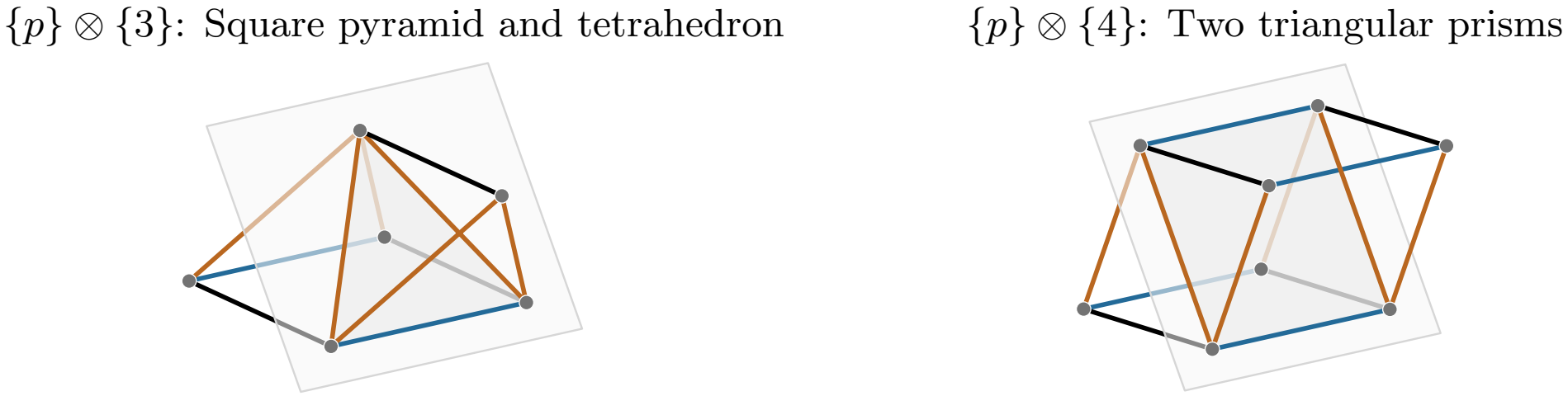
\begin{figure}[H]
\centering
\begin{tikzpicture}[font=\footnotesize,scale=1.55,line join=round,line cap=round,
  within/.style={draw=prismblue,line width=1.05pt},
  between/.style={draw=antiprismorange,line width=1.05pt},
  joining/.style={draw=black,line width=1.05pt}]
\definecolor{prismblue}{HTML}{236A98}
\definecolor{antiprismorange}{HTML}{B96720}
\tikzset{triangle view/.style={x={(1.009822cm,.226719cm)},
  y={(-.410268cm,1.158662cm)},z={(-.733500cm,.338171cm)}},
  square view/.style={x={(.917896cm,.206080cm)},
  y={(-.372920cm,1.053187cm)},z={(-.665266cm,.207684cm)}}}
\newcommand{\transverseplane}[1]{%
  \path[fill=black!3,fill opacity=.55,draw=black!16,line width=.45pt]
    (-.72,{-#1-.16},0)--(.72,{-#1-.16},0)--
    (.72,{#1+.16},0)--(-.72,{#1+.16},0)--cycle;}
\newcommand{\markvertices}[1]{%
  \foreach \vertex in {#1}
    \node[circle,inner sep=0pt,minimum size=3.3pt,fill=black!55,draw=white,line width=.25pt] at (\vertex) {};}
\begin{scope}[triangle view]
  \pgfmathsetmacro{\halfheight}{sqrt(3)/4}
  \coordinate (a) at (-.5,-\halfheight,0); \coordinate (b) at (.5,-\halfheight,0);
  \coordinate (c) at (0,\halfheight,0);
  \coordinate (u) at (-.5,-\halfheight,1); \coordinate (v) at (.5,-\halfheight,1);
  \coordinate (d) at (0,\halfheight,-1);
  \draw[within] (u)--(v);
  \draw[between] (u)--(c)--(v);
  \draw[joining] (u)--(a) (v)--(b);
  \transverseplane{\halfheight}
  \fill[black!8,opacity=.55] (a)--(b)--(c)--cycle;
  \draw[within] (a)--(b);
  \draw[between] (a)--(c)--(b) (a)--(d)--(b);
  \draw[joining] (c)--(d);
  \markvertices{a,b,c,d,u,v}
\end{scope}
\begin{scope}[xshift=4.5cm,square view]
  \coordinate (a) at (-.5,-.5,0); \coordinate (b) at (.5,-.5,0);
  \coordinate (c) at (.5,.5,0);   \coordinate (d) at (-.5,.5,0);
  \coordinate (u) at (-.5,-.5,1); \coordinate (v) at (.5,-.5,1);
  \coordinate (w) at (.5,.5,-1);  \coordinate (z) at (-.5,.5,-1);
  \draw[within] (u)--(v);
  \draw[between] (u)--(d) (v)--(c);
  \draw[joining] (u)--(a) (v)--(b);
  \transverseplane{.5}
  \fill[black!8,opacity=.55] (a)--(b)--(c)--(d)--cycle;
  \draw[within] (a)--(b) (d)--(c) (z)--(w);
  \draw[between] (a)--(d) (b)--(c) (a)--(z) (b)--(w);
  \draw[joining] (c)--(w) (d)--(z);
  \markvertices{a,b,c,d,u,v,w,z}
\end{scope}
\node[anchor=base] at (0,.99) {$\twist{p}{\{3\}}$: Square pyramid and tetrahedron};
\node[anchor=base] at (4.5,.99) {$\twist{p}{\{4\}}$: Two triangular prisms};
\end{tikzpicture}
\caption{Adjacent complementary facets unfolded across their shared transverse
polygon in the slanted plane. The black base edges extend its lower and upper
vertices in opposite directions within their phase planes.}
\label{fig:doubled-level-facets}
\end{figure}

Unfold each pair across its shared polygon (Figure~\ref{fig:doubled-level-facets}).
The lower vertices extend by a unit base edge in one direction and the
upper vertices by a parallel edge in the opposite direction. The two
outer copies of the polygon are translates, so the unfolded pair forms
an oblique prism divided by the shared polygon. The complement contains
$p$ such pairs in each family (Figure~\ref{fig:twisted-families}).

The following corollary identifies the polygonal faces with more than
four sides in either construction.

\begin{corollary}[Polygon faces of the constructions]
\label{cor:construction-polygons}
Every polygonal face with more than $4$ sides in $\polyprod{p}{X_n}$ or $\twist{p}{X_n}$
is either a fiber $p$-gon or a copy of a polygonal face of $X_n$.
In the twisted case, the marking is constant on any such face of $X_n$,
so its direction plane is unchanged by compression and perpendicular
to the fiber plane.
\end{corollary}
\begin{proof}
In a Cartesian product, a $2$-face is a polygon from either factor
or the product of two edges, which is a square. For a twisted product,
the list follows from the $2$-face description in Lemma~\ref{lem:general-twist}.
A polygon of $X_n$ meeting both levels has its vertices on two parallel
lines, each meeting its circumcircle at most twice. A polygon with more
than four sides therefore lies in one level, where compression preserves
distances and directions.
\end{proof}

\begin{corollary}[Uniformity]\label{cor:uniform-constructions}
$\polyprod{p}{X}$ is uniform if and only if $X$ is uniform. An admissible
$\twist{p}{X}$ is uniform if and only if $X=Y\times\unitsegment$ up to congruence,
with $Y$ uniform and the two bases as its marked levels. A point is
allowed for $Y$.
\end{corollary}
\begin{proof}
Every face of a uniform polytope is uniform. Conversely, a Cartesian
product of unit-edge uniform polytopes is uniform: the factor symmetries
act transitively on its vertices, and its facets are products with a
facet of one factor. Induction on dimension gives the product assertion.

If a triangular face of $X$ meets both levels, the full fibers over
its vertices span a face congruent to the nonuniform $\twist{p}{\{3\}}$
by the case $u=0$ in the proof of Lemma~\ref{lem:general-twist}.
Thus in a uniform twisted product every polygonal face of $X$ meeting
both levels is a square by Corollary~\ref{cor:construction-polygons}.
 For $\dim X\ge2$, slice $X$ halfway between its levels. The
vertices of the slice are midpoints of joining edges, and each edge of
the slice lies in one of these squares. Its endpoints therefore represent
two parallel unit joining edges, both perpendicular to the slice edge.
Connectivity of the slice graph makes all joining edges parallel, and
the slice edges span the level directions. Hence the joining edges are
perpendicular to the levels. Every vertex is incident to a joining
edge, since the height can increase along an edge at every lower vertex
and decrease at every upper vertex. The two level faces are consequently
unit translates and $X$ is a right prism. For $\dim X=1$ it is already
a unit segment. With this base marking the twisted product acts on the
segment factor, giving $\twist*{p}{Y\times\unitsegment}=A_p\times Y$, which is uniform
exactly when $Y$ is uniform.
\end{proof}

\section{Commutativity of polygon constructions}\label{sec:general-templates}
A single coordinate formula describes successive polygon products
when each marking is inherited from the starting polytope.
This is automatic when every polygon factor has more than four sides.
The polygon sizes
are admissible exactly when the matrix
in~\eqref{eq:template-metric} is positive definite.

\subsection{Markings descend to the transverse face}
A two-level marking of a full-dimensional polytope $X_r\subset\R^r$
is an affine function $\phi(x)=a\cdot x+b$ taking exactly the values
$0$ and $1$ on its vertices. Its level distance is $1/|a|$.
A vertex partition determines the affine function up to interchange
of levels, so a fixed $X_r$ has only finitely many markings.

\begin{lemma}\label{lem:marking-descent}
For $p>4$, two-level markings of $\polyprod{p}{X_r}$ or $\twist{p}{X_r}$ correspond
bijectively to two-level markings of $X_r$.
\end{lemma}
\begin{proof}
A nonconstant affine function on the polygon plane would put the
vertices of a regular $p$-gon on two parallel lines. Each line meets
its circumcircle at most twice, which is impossible for $p>4$.
A marking is therefore constant along directions in the polygon plane.
Its value on each fiber depends only on the point of the center below
it. The level compression is invertible, so this gives a marking of
$X_r$. Conversely, every
marking of $X_r$ pulls back through that compression and projection.
\end{proof}

\subsection{One formula for repeated constructions}
Choose a CRF polytope $X_r\subset\R^r$ and $k$ polygon parameters
$p_1,\ldots,p_k$. For each $i$, choose a Cartesian or twisted product
with $\{p_i\}$. For a twisted product, choose a two-level marking
$\phi_i(x)=a_i\cdot x+b_i$ of $X_r$. For a Cartesian product, set
$a_i=0$ and $\phi_i=0$. Define
\begin{equation}\label{eq:template-metric}
 G(\mathbf p)=I_r-\sum_{i=1}^k\delta_{p_i}^{\,2}a_i a_i^{\mathsf T},
 \qquad \delta_p^2=\frac1{2(1+c_p)}.
\end{equation}
When $G$ is positive definite, $v^{\mathsf T}Gv$ is the squared length
of a displacement $v$ in $X_r$ after all level compressions.
In this case choose $A$ with $A^{\mathsf T}A=G$.
In mutually perpendicular polygon planes, let $z_{i,j}$ be the vertices
of the regular unit $p_i$-gon. The construction has vertex set
\begin{equation}\label{eq:template-vertices}
 \left\{\left(
 R_{\pi\phi_1(x)/p_1}z_{1,j_1},\ldots,
 R_{\pi\phi_k(x)/p_k}z_{k,j_k},Ax\right):
 x\in\operatorname{Vert}(X_r),\ 0\le j_i<p_i\right\},
\end{equation}
where $R_\theta$ is rotation through $\theta$ in the indicated plane.

\begin{proof}[Proof of Proposition~\ref{prop:interchange}]
Let $G_0$ be the metric on $X_r$ after the preceding compressions.
A Cartesian product leaves it unchanged. For a twisted product, the inherited
marking is constant in all earlier polygon planes, so its squared
height is $(h^{(i)})^2=(a_i^{\mathsf T}G_0^{-1}a_i)^{-1}$.
Compression reduces $(h^{(i)})^2$ by $\delta_{p_i}^2$
(Appendix~\ref{sec:twist-construction}). Since the change in marking
along $v$ is $a_i\cdot v$, the squared length of $v$ decreases by
$\delta_{p_i}^2(a_i\cdot v)^2$.
The rank-one positive-definiteness criterion gives
\[
 (h^{(i)})^2>\delta_{p_i}^2
 \quad\Longleftrightarrow\quad
 G_0-\delta_{p_i}^2a_i a_i^{\mathsf T}>0.
\]
Thus, if the polygon products are admissible in some order, then
$G(\mathbf p)>0$. Conversely, if $G(\mathbf p)>0$, every partial metric
in any order is positive definite, since it is obtained by adding back
positive semidefinite terms. Hence the polygon products are admissible
in every order.

Each step leaves the earlier polygon planes unchanged. In any
order we therefore obtain the vertices in~\eqref{eq:template-vertices},
up to an orthogonal change of coordinates on the compressed $X_r$
and a permutation of the polygon planes. Their convex hull is a
unit-edge CRF polytope of dimension $r+2k$ by the product rule and
Lemma~\ref{lem:general-twist}.
\end{proof}

\section{Finiteness for bounded polygon sizes}\label{sec:finiteness}

The following lemma turns a finite set of possible facet shapes into
finiteness of the polytopes themselves. It also gives finiteness under
a bound on polygon sizes in every dimension.

Our proof of the lemma follows two answers to a question by Winter on
MathOverflow~\cite{panov-finiteness}.
In dimension $3$ we follow Magma's argument
using the angular defect at a vertex, as in Gr\"unbaum and Johnson's
vertex bound~\cite[p.~578]{grunbaum-johnson}. In higher dimensions
we follow Panov's argument using spherical vertex figures, with
mr\_e\_man's simplification of the lower bound on normal
volumes. We include the proof for completeness.

The lemma allows any finite list of convex facets of fixed size and
shape. As mr\_e\_man observed~\cite{bounded-polygons-discussion},
induction on dimension extends this conclusion from prescribed facets
to prescribed polygonal faces.
The corollary below uses the assumption that every $2$-face is
a regular polygon. A regular unit-edge polygon is determined up to
congruence by its number of sides, so a bound on that number gives
finitely many possible $2$-faces up to congruence.

\begin{lemma}[Finite facet set]\label{lem:finite-facets}
Let $d\ge3$, and let $\mathcal C$ be a finite set of convex
$(d-1)$-polytopes, with their sizes and shapes fixed. Up to congruence,
there are only finitely many convex $d$-polytopes whose facets are
congruent to members of $\mathcal C$.
\end{lemma}
\begin{proof}
First suppose $d=3$. The polygon angles in $\mathcal C$ form a
finite set with positive minimum. Consequently there are only
finitely many sums of these angles below $2\pi$. The angular defect
at each vertex is positive and is $2\pi$ minus one of these sums.
It therefore has a common positive lower bound $\delta$.
The total defect is $4\pi$, so there are at most $4\pi/\delta$ vertices.

Now suppose $d\ge4$. For a vertex $v$ of such a polytope $Q$, let
$\mathcal V_v$ be its \emph{spherical vertex figure}: the set of
unit directions from $v$ into $Q$, lying in the unit sphere
$\mathbb S^{d-1}\subset\R^d$.
It is a full-dimensional convex spherical polytope contained in an
open hemisphere. Indeed, a linear functional strictly maximized at
$v$ is strictly negative on all directions into $Q$.

Each facet at $v$ contributes a spherical $(d-2)$-polytope to
$\partial\mathcal V_v$. Its shape is determined by the facet and
its chosen vertex, so these shapes form a finite set.
Let $a>0$ be their least $(d-2)$-volume, and write
$s_k=\operatorname{vol}_k(\mathbb S^k)$.
The boundary-volume bound for spherical convex bodies gives
\begin{equation}\label{eq:vertex-figure-area}
 m_v a\le\operatorname{vol}_{d-2}(\partial\mathcal V_v)
       \le s_{d-2},
\end{equation}
where $m_v$ is the number of facets at $v$.
For completeness, the second inequality follows from the spherical
Crofton formula: boundary volume is proportional to the average
number of intersections with a great circle. Almost every great
circle meets the boundary of a convex body in an open hemisphere
at most twice, whereas it meets a great $(d-2)$-sphere twice.
Thus $m_v$ is bounded independently of $Q$.

There are only finitely many ways to identify faces of a bounded
number of spherical polytopes from the fixed finite set.
For each identification, spherical Cauchy rigidity gives at most
one convex realization in an open hemisphere, up to isometry
\cite[Theorem 27.2]{pak}. Its dimension is $d-1\ge3$, as required
by that theorem. The possible spherical vertex figures therefore
form a finite set of geometric shapes.

The outward normal cone at $v$ is determined by its vertex figure:
\[
 N_Q(v)=\{u:u\cdot x\le0\text{ for every }x\in\mathcal V_v\}.
\]
Its spherical $(d-1)$-volume
$\omega_v=\operatorname{vol}_{d-1}(N_Q(v)\cap\mathbb S^{d-1})$
is positive. If no vertex figure is realizable, there is no such $Q$.
Otherwise the finite set of realized vertex figures supplies a common
lower bound $\omega_v\ge\eta>0$.
The vertex normal cones cover $\R^d$ with disjoint interiors,
so
\begin{equation}\label{eq:vertex-curvature-bound}
 \sum_{v\in\operatorname{Vert}(Q)}\omega_v=s_{d-1},
 \qquad
 |\operatorname{Vert}(Q)|\le\frac{s_{d-1}}{\eta},
\end{equation}
where $\operatorname{Vert}(Q)$ denotes the vertex set.

In either case, the number of vertices is bounded. There are then
only finitely many face-incidence patterns, assignments of facet
shapes from $\mathcal C$, and identifications of their vertices.
For each assignment, Euclidean Cauchy rigidity gives at most one
convex realization up to congruence~\cite[Theorem 27.2]{pak}.
This proves finiteness.
\end{proof}

\begin{corollary}[Bounded polygon sizes]\label{cor:bounded-polygons}
For each dimension $d\ge2$ and integer $B$, there are only finitely
many unit-edge CRF $d$-polytopes whose polygonal faces have
at most $B$ sides, up to congruence.
\end{corollary}
\begin{proof}
In dimension $2$, the list consists of the regular polygons with
$3$ through $B$ sides. Inductively, the facets in dimension $d$
belong to a finite set by the result in dimension $d-1$.
Lemma~\ref{lem:finite-facets} then applies.
\end{proof}

\section{Angle comparison and completion in higher dimensions}\label{sec:completion-details}

We compute the angle at a mixed peak and show how the half-turn
condition in Section~\ref{sec:recursive-proof} determines the whole polytope.

\subsection{The intrinsic angle at a mixed peak}\label{sec:five-d-excess}
The calculation reduces to the lateral edge of an antiprism.
As in Section~\ref{sec:comparison-peaks}, let $F$ be a structure facet
projecting onto a mixed center facet $G$, and let $H$ be a comparison
peak of $F$. Let $h$ be the level distance in $H$ and $h'$
the compressed distance in $G$. Project $F$
orthogonally along the $(d-4)$-dimensional space of directions in $G$
along which the phase is constant. These directions are also parallel
to $H$ since the affine lift adds a constant polygon component on each level.
Thus projecting along $H$ can be done in two stages. The first projection
leaves a three-dimensional antiprism of height $h'$ with $H$ reduced
to a lateral edge of length $h$, since $h^2=(h')^2+\delta_p^2$.
The second projects along that edge, just as in dimension $4$.

In the base plane take unit directions along the inward radius through
the chord midpoint and along the chord. Each of the two triangles at
the lateral edge has a unit base edge. Directed away from the lateral
edge, these have components $(\sin t,\pm\cos t)$ in those directions,
where $t=\pi/(2p)$, since the radii to their midpoints make angles
$\pm t$ with the radius to the chord midpoint. Projection along
the lateral edge preserves the radial component and shortens the chord
component by the factor $h'/h$. Thus the inward radius bisects the wedge and
\begin{equation}\label{eq:structure-gamma}
 \tan\!\left(\frac{\pi-\alpha_F}{2}\right)
 =\frac{h}{h'}\tan\!\left(\frac{\pi}{2p}\right).
\end{equation}
For $h=1$ and $h'=h_p$ this gives~\eqref{eq:lateral-angles}.

\subsection{Completion from one center facet}\label{sec:five-d-zero}
\begin{proposition}[Completion from the half-turn condition]\label{prop:zero-excess-completion}
Consider a $p$-structure as in Section~\ref{sec:recursive-structures}
and a center facet $G$, chosen mixed if the structure is twisted.
Zero excess at one comparison peak over $G$ exposes a CRF
$(d-2)$-face projecting bijectively onto $C_p$.
If the excess vanishes at every comparison peak over $G$,
then $Q=K_p$. It is $\polyprod{p}{X_{d-2}}$ or $\twist{p}{X_{d-2}}$ for a CRF
$(d-2)$-face $X_{d-2}$ of $Q$.
\end{proposition}
\begin{proof}
Write $C=C_p$ and $K=K_p$. As in Lemma~\ref{lem:ring-comparison},
we first recover the transverse face, then identify $K$ and show
that $Q=K$.

\emph{The transverse face.}
Project along a peak $H$ of zero excess
in the facet $F$ over $G$. By Section~\ref{sec:comparison-peaks}, the
plane $\Pi$ perpendicular to the bisector of the wedge of $F$ supports
the corner of $Q$.

Over a center vertex outside $G$, take the vertex $w$ of the designated
base in the position selected by $H$ for its phase. This position is
defined for every phase because $G$ is mixed in the twisted case.
The displacement from any point of $H$ to $w$ has zero polygon
component in the aligned case. In the twisted case this component
is parallel to the chord, hence perpendicular to the radius through
its midpoint. In either case $w$ projects into $\Pi$, away from the
corner vertex since its center lies outside $\aff G$.

By Lemma~\ref{lem:half-turn}, the corner has three faces and meets
$\Pi$ along a single edge.
The inverse image of $\Pi$ exposes a
face $X$ of $Q$ of dimension at most $\dim H+1=d-2$.
Above every center vertex the selected vertex of its
phase lies in this hyperplane, so $X$ projects onto all of $C$. Since
$\dim C=d-2$, projection on the affine hull of $X$ is bijective onto
$M_p$. Consequently $X$ is exactly the convex hull of the selected
vertices and is a CRF $(d-2)$-face.

\emph{Aligned structures.}
Here $X=\{a\}\times C$, so $K=\polyprod{p}{C}=\polyprod{p}{X}$.

\emph{Twisted structures.}
The polygon component of the inverse projection
$C\to X$ is affine and takes the two chord endpoints as its vertex
values. Thus the phase is
affine on $C$, and its two levels are parallel hyperplanes. Projection
preserves directions along the levels. If their distance in $C$ is $h_C$,
their squared distance in $X$ is $h_C^2+\delta_p^2$ by orthogonality.
Compressing this marking recovers $C$, and restoring all the polygon
vertices gives $K=\twist{p}{X}$.

\emph{From $K$ to $Q$.}
Suppose the excess vanishes at every comparison peak over $G$.
At each such peak the corner of $K$ contains all three edges of the
corner of $Q$, two from $F$ and the third from the projected transverse
face. Thus the corners coincide. As in Lemma~\ref{lem:ring-comparison},
adding back the directions parallel to the peak gives equal tangent
cones at a relative interior point of the peak. Every supporting
halfspace of $K$ through the peak therefore contains $Q$.

Every complementary facet of $K$ contains a transverse copy of $X$
(Section~\ref{sec:two-products} and Lemma~\ref{lem:general-twist}).
Over $G$ this copy selects a single polygon vertex in the aligned case
and two consecutive vertices of opposite phases in the twisted case, since
$G$ is then mixed. Its restriction to $G$ is therefore a comparison
peak of $F$. Thus every complementary facet supports $Q$. The structure
facets already support $Q$, so $Q$ lies in every facet halfspace of $K$,
giving $Q=K$.
\end{proof}

\section{Two-level markings of CRF polyhedra}\label{sec:two-level-proof}

\begin{proof}[Proof of Proposition~\ref{prop:two-level-markings}]
The two supporting planes expose disjoint faces covering all vertices.
Either face may be an edge or a vertex. Thus the vertex count cannot
exceed the sum of the two largest face sizes. This bound excludes
all but $15$ of the $108$ exceptional polyhedra on the classical
list~\cite{johnson,zalgaller}. We use the standard numbering
$J_1,\ldots,J_{92}$ of the Johnson solids. In the truncated tetrahedron and
$J_7,J_{14},J_{26},J_{62},J_{63},J_{64}$, any two faces whose
sizes sum to at least the vertex count intersect.

This leaves the tetrahedron, $J_1$ through $J_5$, $J_{12}$, and $J_{49}$.
For the first six, inspection gives exactly the eight pairs in
Figure~\ref{fig:two-level-inputs}(a)--(h) up to symmetry.

For $P_q$ and $A_q$ with $q>4$, only the bases can cover all $2q$
vertices. The same holds for $A_4$. In the cube and octahedron all
pairs of opposite faces are equivalent. The only additional marking is
the square and opposite edge of $P_3$ in panel~(i).

It remains to exclude two solids. In the triangular bipyramid $J_{12}$ the equatorial centroid is
the midpoint of the apices. With heights normalized to $0$ and $1$,
the mean height of the three equatorial vertices can equal that of
the two apices only if all five heights agree.
A marking of the augmented triangular prism $J_{49}$ would give its
triangular prism and square pyramid the same level distance $h$.
By direct projection, the possible values of $h^2$ are $1$ and $3/4$
for the base and side markings of the triangular prism, and $1/2$
and $2/3$ for the square pyramid in panels (c) and (d).
These sets are disjoint.

Each solid in Figure~\ref{fig:two-level-inputs} is inscribed. In its
usual base marking the perpendicular bisector plane of a joining edge
meets the common axis at the circumcenter. For a pyramid with base $\{q\}$ or a cupola with
top $\{q\}$, the squared level distance is $h^2=1-\rho_q^2$,
where $\rho_q=1/(2\sin(\pi/q))$ is the circumradius of $\{q\}$.
A joining edge projects to a radius in the pyramid. In the cupola
a joining edge of a lateral square projects to the difference of
the apothems $\tfrac12(\cot(\pi/(2q))-\cot(\pi/q))=\rho_q$.
In (b), direct projection gives $h^2=1/2$, and in (j) and (k)
it gives $1$ and $h_q^2$, respectively.

The minimum $h^2$, in (e) and (h), is $(5-\sqrt5)/10=\delta_5^2$.
All other values exceed $\delta_3^2=1/3$. Since $\delta_p$ decreases
strictly with $p$, the criterion $h>\delta_p$ in
Appendix~\ref{sec:twist-construction} gives the admissible values of $p$
stated in Section~\ref{sec:five-d-twists}.
\end{proof}

\FloatBarrier

\section*{Statements and Declarations}
\paragraph{Use of large language models.}
OpenAI Astra was used extensively in developing the mathematical arguments
and preparing this manuscript. Fable was used for mathematical exploration,
reviews of the arguments, and preparation of the polytope-model illustrations.
The author proposed that additional vertices force geometric excess that
bounds the polygon parameter, suggested the two-sided angle bound in
Section~\ref{sec:ring-comparison}, and guided the development toward a
recursive classification. Through iterative discussion, AI tools contributed
substantive lemmas and proposed proofs, including the analysis of the
corner at zero excess, substantial portions of the uniform inductive
argument, and the proof of
Proposition~\ref{prop:two-level-markings}. In response to the author's
question about the cutoff in higher dimensions, OpenAI Codex proposed
the construction and proof of Proposition~\ref{prop:cutoff-growth}.
The tools also assisted with computational
checks, examination of possible gaps, and drafting and revision of the
exposition. The author takes responsibility for the mathematical claims,
verification, and final text.

\paragraph{Competing interests.} The author has no financial or
non-financial interests related to this work.
\paragraph{Funding.} No funding was received for this work.

\end{document}